\documentclass[11pt,reqno,a4paper]{amsart}
\usepackage[T1]{fontenc}
\usepackage{lmodern}
\usepackage[width=154mm,height=236mm,centering,headsep=7mm]{geometry}
\usepackage{amssymb,mathtools}
\usepackage[expansion=false]{microtype}
\usepackage[hidelinks,bookmarksnumbered]{hyperref}
\hypersetup{pdftitle={Etale Correspondences, Ramification at Infinity, and Plane Keller Maps},
 pdfauthor={Yucai Su},
 pdfsubject={Algebraic geometry and the plane Jacobian problem}}
\newtheorem{mainthm}{Theorem}

\newtheorem{theorem}{Theorem}[section]
\newtheorem{proposition}[theorem]{Proposition}
\newtheorem{lemma}[theorem]{Lemma}
\newtheorem{corollary}[theorem]{Corollary}
\theoremstyle{definition}
\newtheorem{remark}[theorem]{Remark}
\numberwithin{equation}{section}
\newcommand{\A}{\mathbb A}
\newcommand{\C}{\mathbb C}
\newcommand{\PP}{\mathbb P}
\newcommand{\Z}{\mathbb Z}
\newcommand{\Gm}{\mathbb G_m}
\newcommand{\OO}{\mathcal O}
\newcommand{\dd}{\mathrm d}
\newcommand{\et}{\'etale}
\newcommand{\Wbar}{\overline W}
\newcommand{\Cbar}{\overline C}
\newcommand{\eps}{\varepsilon}
\newcommand{\fin}{\mathrm{aff}}
\newcommand{\diag}{\Delta}
\DeclareMathOperator{\ord}{ord}
\DeclareMathOperator{\Tr}{Tr}
\DeclareMathOperator{\Aut}{Aut}
\DeclareMathOperator{\Ram}{Ram}
\allowdisplaybreaks[1]
\DeclareMathOperator{\Res}{Res}
\newcommand{\Kbar}{\overline{\C(t)}}

\title[\'Etale correspondences and plane Keller maps]
{\'Etale Correspondences, Ramification at Infinity,\\
and Plane Keller Maps}
\author{Yucai Su}
\address{School of Science, Jimei University, Xiamen, Fujian 361021, China}
\email{yucaisu@jmu.edu.cn}
\thanks{Yucai Su was supported in part by the National Natural Science
Foundation of China (Grant No.~12671036).}
\date{}

\begin{document}
\begin{abstract}
We classify closed correspondences between affine planes with
\'etale projections inducing the same area form, a finite coordinate
projection and twice-punctured general coordinate sections.
The classification gives a Laurent polynomial normal form, an
exactness criterion and sharp degree bounds under sublinear growth.

For the off-diagonal self-fiber product of a plane Keller map,
the degree valuation has ramification index two precisely when
a branch occurs along the diagonal at infinity. This branch is
unique and is detected by the parity of a mixed intersection
number computed from finitely many Laurent coefficients on a
general line.

We determine the degrees and non-proper values of
polynomial shear projections and show how the degree valuation
changes under the corresponding compactifications.

We express the genera and punctures of general sections in terms
of ramification and missing divisors in finite normalizations.
The resulting bounds relate the affine singularities of general
line images to the non-proper geometry of the map. In particular,
a nontrivial automorphism of the function field extension forces
the reduced pullback of the unramified missing divisor to have
degree at least three.
\end{abstract}
\maketitle

\section{Introduction}\label{sec:intro}

\subsection{\'Etale correspondences and finite coordinate projections}
Let $S\subset\A^2_{t,u}\times\A^2_{s,v}$ be a closed irreducible
surface over $\C$. Suppose that the two projections $p_1,p_2$ are
\et{} and induce the same area form
\begin{equation}\label{eq:area}
             \dd t\wedge\dd u=\dd s\wedge\dd v .
\end{equation}
Assume that the joint coordinate projection
\begin{equation}\label{eq:joint}
       \pi=(t,s)\colon S\longrightarrow\A^2
       \quad\text{is finite}.
\end{equation}
The maps $p_i$ can fail to be proper, and $\pi$ can ramify.
How do the two coordinate pencils constrain the degrees of these
maps and the embedding of $S$?

By \eqref{eq:area} the form $\omega=u\,\dd t-v\,\dd s$ is closed.
The correspondence is \emph{exact} if $\omega=\dd H$ for some
$H\in\OO(S)$. Put $q_i=\deg p_i$, with degrees taken on function
fields. A \emph{puncture} is a point added in the smooth projective
completion of a smooth affine curve.

\begin{mainthm}[Classification of twice-punctured correspondences]\label{thm:normal}
Suppose general fibers of $t$ and of $s$ both have two punctures.
After replacing $u$ by $u-Q_1(t)$ and $v$ by $v-Q_2(s)$ for
polynomials $Q_1,Q_2$, there are coordinates
$(t,z)$ identifying $S$ with $\A^1\times\Gm$ in which
\begin{equation}\label{eq:normal}
 u=z^{q_1},\qquad v=\lambda z^k,\qquad
 s=\frac{q_1}{\lambda k}\,t z^{q_1-k}+R(z),
 \qquad |k|=q_2 ,
\end{equation}
where $\lambda\in\C^*$ and $R\in\C[z,z^{-1}]$.
Write $j_-,j_+$ for the smallest and largest exponents of $R$ and
put $g=\gcd(q_1,q_2)$. The precise restrictions on $R$ are
\begin{enumerate}
\item $j_-<\min(0,q_1-k)$ and $j_+>\max(0,q_1-k)$,
\item if $g>1$, exactly one exponent of $R$ with nonzero
coefficient is not divisible by $g$, and that exponent is coprime
to $g$.
\end{enumerate}
Conversely, every such choice of data gives a closed embedding of
$\A^1\times\Gm$ with the stated properties. The degree of
$(t,s)$ is $j_+-j_-$, and $u\,\dd t-v\,\dd s$ is exact if and
only if the coefficient of $z^{-k}$ in $R$ vanishes.
\end{mainthm}

The omitted value of $u$ on a general $t$-fiber is initially
rational in $t$. The area identity makes it polynomial. Separation
of points then imposes the support condition on $R$. For the
degree bounds we use the original coordinates and the condition
\begin{equation}\label{eq:growthfree}
 |u|+|v|=o(|t|+|s|)\quad\text{as }|t|+|s|\longrightarrow\infty .
\end{equation}

\begin{mainthm}[Sharp degree bounds]\label{thm:free}
Under the hypotheses of Theorem~\ref{thm:normal}, let
$q_1=q_2=q$ and $d=\deg(t,s)$.
\begin{enumerate}
\item If $S$ is exact and satisfies \eqref{eq:growthfree}, then
$d\geq\max\{4,2q+1\}$. Equality is attained for every $q\geq1$.
\item Suppose exchange $(t,u,s,v)\mapsto(s,v,t,u)$ preserves
$S$ and acts freely. Then $q$ is odd and $S$ is exact.
After the same change of the second coordinate on both planes,
the normal form is
\begin{equation}\label{eq:free}
 u=z^q,\qquad v=-z^q,\qquad s=-t+R(z),\qquad R(-z)=R(z).
\end{equation}
If \eqref{eq:growthfree} holds, the change can be taken to be a
translation and $d\geq 2q+2$. Equality is attained for every odd $q$.
\end{enumerate}
\end{mainthm}

For odd $q\geq1$ the family
\begin{equation}\label{eq:exintro}
 (t,z)\longmapsto(t,z^q,-t+z^{2q}+z^{-2},-z^q),
       \qquad z\in\C^* ,
\end{equation}
attains the second bound. The coordinates recover $z^{-2}=s+t-u^2$
and $z^{\pm1}=u(z^{-2})^{(q\mp1)/2}$. Exchange acts by
$(t,z)\mapsto(s,-z)$.

\subsection{Correspondences associated with Keller maps}
A plane \emph{Keller map} is a polynomial map
$\sigma=(F,G)\colon\A^2\to\A^2$ with $J=F_xG_y-F_yG_x\in\C^*$.
The plane Jacobian conjecture asks whether every such map is an
automorphism \cite{BCW,Essen,Keller}. Consider its off-diagonal
self-fiber product
\begin{equation}\label{eq:V}
 V=\bigl(\A^2\times_{\sigma,\A^2,\sigma}\A^2\bigr)\setminus\diag
  =\{(p_1,p_2)\mid \sigma(p_1)=\sigma(p_2),\ p_1\ne p_2\}.
\end{equation}
Write $N=[\C(x,y):\C(F,G)]$ and $V=\coprod_{j=1}^{\kappa}W_j$.
All statements about a component $W$ are conditional on its existence.
Each is a smooth closed affine surface, and its projections $p_i$
make it an exact \et{} correspondence with
\begin{equation}\label{eq:qb}
 q=q_W=\deg(p_1|_W)=\deg(p_2|_W),\qquad
 \sum_W q_W=N-1 .
\end{equation}

When the joint projection is finite, each general coordinate
section of a Keller correspondence has at least two punctures
(Lemma~\ref{lem:notfinite}). Theorems~\ref{thm:normal}
and~\ref{thm:free} describe this extremal case. If both pencils
attain the minimum, recovery of a point from one coordinate and
the common image forces $q_W=1$ (Corollary~\ref{thm:two}).
For degree-$m$ shear sections the lower bound rises to $m+1$.
Corollary~\ref{cor:minimal} relates equality to the same rigidity.

Let $(X,Y)$ be polynomial coordinates on the source plane and write
$X_i=X(p_i)$ and $Y_i=Y(p_i)$. Set
$\kappa_{23}=\#\{W\mid q_W\in\{2,3\}\}$.

\begin{mainthm}[Degree gap for Keller correspondences]\label{main:gap}
Suppose that $\pi=(X_1,X_2)$ is finite on $W$ and that on $W$
\begin{equation}\label{eq:little}
 |Y_1|+|Y_2|=o(|X_1|+|X_2|)
 \quad\text{as } |X_1|+|X_2|\longrightarrow\infty .
\end{equation}
Then
\[
 d_W=\deg(\pi|_W)\ \geq\
 \begin{cases}
 q_W+4 &\text{if } q_W=2\text{ or }3,\\
 q_W+3 &\text{otherwise}.
 \end{cases}
\]
If these hypotheses hold on all of $V\ne\varnothing$, then
\begin{equation}\label{eq:sumgap}
 d=\sum_W d_W\quad\text{is even},\qquad
 d\geq \max\{6,N-1+3\kappa+\kappa_{23}\}.
\end{equation}
\end{mainthm}

Under the hypotheses of \eqref{eq:sumgap} one has $d\geq8$, since $N\geq6$ for a noninvertible plane
Keller map \cite[Theorem~6.12]{Zoladek}, \cite[Theorem~9.1]{Sigray}.
For $q_W=2,3$ the extra unit in the degree bound comes from
simultaneous ramification at two punctures (Lemma~\ref{lem:simplepole}).

\subsection{The degree valuation and the diagonal at infinity}
Let $L=\PP^2\setminus\A^2$ and $\Delta_L=\{(a,a)\mid a\in L\}$.
In $\PP^2\times\PP^2$ write $\Wbar$ for the closure of $W$ and
$H_i$ for the line class from the $i$th factor. Set
\[
 b=b_W=H_1H_2\cdot[\Wbar],\qquad
 \eps_W=\mathbf 1_{\{\Delta_L\subset\Wbar\}},\qquad
 \epsilon=\sum_W\eps_W .
\]
The mixed degree $b_W$ counts pairs on two independent general
lines. For a common direction the possible correction is governed
by the index of the degree valuation
\begin{equation}\label{eq:degindex}
 e_\infty=\gcd\{\deg H(F,G)\mid H\in\C[U,V]\setminus\C\}.
\end{equation}
Indeed $\ord_L(f)=-\deg f$ for a nonzero polynomial $f$, so
$\ord_L(\C(F,G)^*)=e_\infty\Z$. Choose linear coordinates with
$A=[1:0:0]\in L$ and write $p_i=(x_i,y_i)$. For polynomials
$P,Q$ of degrees $m,n\geq2$ consider
\begin{equation}\label{eq:pi}
 \pi_{P,Q}=(x_1+P(y_1),\,x_2+Q(y_2))\colon W\longrightarrow\A^2 .
\end{equation}
Both pencils meet $L$ only at $A$. Write $\deg_+R=\deg R$ for
nonconstant $R$ and $\deg_+R=0$ for constants. A non-proper value
is a finite limit of images of a sequence escaping to infinity.

\begin{mainthm}[Ramification at infinity and shear projections]\label{main:degree}
One has $b_W\geq q_W+2$, $\epsilon\leq1$ and
\begin{equation}\label{eq:valuation}
 e_\infty=1+\epsilon.
\end{equation}
Choose the direction $A$ outside a finite subset of $L$.
The following statements hold simultaneously for all $P,Q$ as in
\eqref{eq:pi}.
\begin{enumerate}
\item If $\eps_W=0$, the projection is finite of degree $mnb_W$.
\item If $\eps_W=1$, there are constants $\alpha,\beta\in\C$,
independent of $P,Q$, for which
\begin{equation}\label{eq:degree}
 R(T)=Q(\beta-T)+P(T),\qquad
 \deg\pi_{P,Q}=mn(b_W-1)+\deg_+R .
\end{equation}
The projection is finite if and only if $R$ is nonconstant.
If $R$ is constant, its non-proper value set is the line
$u+v=\alpha+R$ in the target with coordinates $(u,v)$.
\end{enumerate}
The component with $\eps_W=1$, if present, is preserved by exchange.
It can occur only if both $\deg F$ and $\deg G$ are even.

In particular, any common shear $P=Q$ of even degree $m\geq2$
gives a finite projection on every component. Its degree and an
estimate valid on all of $V$ are
\begin{align}
 \deg(\pi_{P,P}|_W)&=m^2(b_W-\eps_W)+m\eps_W ,
       \label{eq:evenintro}\\
 |y_1|^m+|y_2|^m&\leq C_P\bigl(1+|x_1+P(y_1)|+|x_2+P(y_2)|\bigr).
       \label{eq:powerintro}
\end{align}
\end{mainthm}

A quadratic shear supplies both hypotheses of Theorem~\ref{main:gap}.
The same projection also determines the ramification of the
\emph{new} degree valuation. Write primes for the invariants
defined in the coordinates $X=x+P(y)$, $Y=y$. For every $m\geq2$,
Theorem~\ref{thm:change} gives
\begin{equation}\label{eq:transformintro}
 b'_W=\deg(\pi_{P,P}|_W)+\eps'_W,\qquad
 e'_\infty=2\ \Longleftrightarrow\
 \pi_{P,P}\text{ is nonfinite on some component}.
\end{equation}
In particular every common even shear in a general direction
gives $e'_\infty=1$, irrespective of the original index.

\subsection{Mixed degrees and affine singularities}
Put $D=\deg F$. On a general line choose a branch of
$T=F^{1/D}$ at infinity and expand $G=\sum c_jT^j$. For $\zeta^D=1$ put
\begin{equation}\label{eq:weights}
 h_\zeta=\max\bigl(\{2-D\}\cup
      \{j>2-D\mid c_j\ne0,\ \zeta^j\ne1\}\bigr).
\end{equation}
Then
\begin{equation}\label{eq:sumweights}
 \mathcal I:=\sum_{\zeta^D=1}h_\zeta
   =1+\sum_W b_W=\deg H(F,G),
\end{equation}
where $H$ defines the image of a general line and is irreducible.
By Theorem~\ref{prop:valuation} we have
\[
 e_\infty=2
 \ \Longleftrightarrow\
 \Delta_L\subset\overline V
 \ \Longleftrightarrow\
 \mathcal I\equiv0\pmod 2 .
\]
Let $\delta_{\fin}$ be the sum of the affine $\delta$-invariants.
The image of a general line $\ell$ has only ordinary multiple
points. For $\delta_1=\delta_{\fin}(\sigma(\ell))$ we obtain
\begin{equation}\label{eq:deltaintro}
 2\delta_1=\mathcal I-1-\epsilon\geq N-1+2\kappa-\epsilon .
\end{equation}
If $P$ has even degree $m\geq2$ and the direction is general,
then for \emph{every} $c\in\C$,
\begin{equation}\label{eq:deltam}
 \delta_{\fin}\bigl(\sigma(\{x+P(y)=c\})\bigr)
       =m^2\delta_1+\frac{m\epsilon}{2}.
\end{equation}
For odd degree the count can drop on at most one member of the
pencil (Proposition~\ref{prop:odd}).

\subsection{Ramification and missing divisors}
Fix $p_i|_W$ and let $\nu_i\colon Z_i\to\PP^2$ be the normalization
in $\C(W)$. The surface $W$ is open in $Z_i^\fin=\nu_i^{-1}(\A^2)$.
For the missing prime divisors $E$ of $Z_i^\fin\setminus W$, set
\begin{equation}\label{eq:brdef}
 (B_i,M_i,U_i)=\sum_E(e_E-1,1,\mathbf 1_{\{e_E=1\}})
                       \deg((\nu_i)_*E) .
\end{equation}
Here $e_E$ is the ramification index and degrees are taken after
projective closure. We include $W$ in the subscripts when needed.
Over a general point of $L$ let $e_{ij}$ be the indices repeated
according to residue degrees, so $\sum_{j=1}^{h_i}e_{ij}=q$.
Put $c_i(m)=\sum_j\gcd(m,e_{ij})$.

\begin{mainthm}[Section invariants and boundary geometry]\label{main:genus}
In a general direction, for any polynomial $P$ of degree $m\geq2$
and general $t$, the section $x_i+P(y_i)=t$ of $W$ is smooth and
geometrically integral. Its genus $g_i(m)$ after completion and
its puncture count $r_i(m)$ satisfy
\begin{equation}\label{eq:genusform}
 2g_i(m)-2=mB_i-q-c_i(m),\qquad r_i(m)=mM_i+c_i(m).
\end{equation}
These formulas include general lines for $m=1$. Moreover,
\begin{equation}\label{eq:missingintro}
 b_W\geq q_W+\max\{2,M_{1,W}+U_{1,W},M_{2,W}+U_{2,W}\}.
\end{equation}
\end{mainthm}

An unramified missing point contributes a puncture and, by
Lemma~\ref{lem:simplepole}, forces a pole of order at least two
on a general line section. This accounts for the extra $U_i$.

Let $\rho\colon Z\to\A^2$ normalize the target in $\C(x,y)$.
Write $\mathcal M_\sigma$ for the pushforward of the reduced
divisorial complement of the source in $Z$ and $\mathcal U_\sigma$
for the part coming from index-one divisors. Then
\begin{align}
 \mathcal I-N&\geq\max\{2\kappa,
      \deg(\sigma^*(\mathcal M_\sigma+\mathcal U_\sigma))\},
       \label{eq:globalintro}\\
 2\delta_1&\geq N-1-\epsilon+
       \deg(\sigma^*(\mathcal M_\sigma+\mathcal U_\sigma)).
       \label{eq:globaldelta}
\end{align}
These bounds relate affine singularities to the non-proper
geometry of $\sigma$. The missing divisors also constrain field
automorphisms. For example, if the reduced support of
$\sigma^*\mathcal U_\sigma$ has degree at most two, then
$\Aut_{\C(F,G)}\C(x,y)$ is trivial (Corollary~\ref{cor:unitsheets}).
Corollary~\ref{cor:geometric} gives a joint lower bound for the
ramified and unramified contributions in terms of $N$.

\subsection{Relation to earlier work}
The boundary of an affine surface
constrains the uniqueness of its untwisted $\Gm$-fibrations
\cite{Tanimoto}. Our starting point is a pair of given pencils.
Theorem~\ref{thm:normal} determines their simultaneous embedding,
including the arithmetic restrictions on the support of $R$.
Exact differentials occur in Wright's work on affine line bundles
\cite[Theorem~3.3]{Wright}. Here a single Laurent coefficient
decides exactness.

In \cite{Su} the author studied the affine surface associated with
a hypothetical counterexample to the plane Jacobian conjecture.
Here we compute the intersections on its closure in
$\PP^2\times\PP^2$. In dimension two the divisibility
$e_\infty\mid2$ follows already from Borisov's transformation rule
\cite{Borisov}. Theorem~\ref{prop:valuation} identifies the branch
that realizes index two. Theorems~\ref{main:degree}
and~\ref{thm:change} compute its contribution to the degree and
determine when it persists after a change of compactification.

Abhyankar's expansion criterion
\cite[Section~20, (20.4)--(20.5.8)]{Abh} controls Laurent
coefficients under translation of a line. Varying the slope as
well separates the mixed intersection from the contribution of a
common direction. In Section~\ref{sec:shear} we compare this count
with a discriminant calculation on the image curve. For the
Taylor resultant and conductor formulas see \cite{Taylor}.

Gwo\'zdziewicz \cite{Gwo} and Yang and Du \cite{YangDu} give
invertibility criteria from injectivity on a line and smoothness
of its image. We count the singularities and use the complement
theorem of Blanc, Furter and Hemmig \cite{BFH} to restrict
degree-one components. For non-proper values and expansions at
infinity see \cite{Chau,Jelonek,ML,Moh}. The geometric degree $N$
is studied in \cite{Domrina,Orevkov,Zoladek}. A recent preprint
\cite{Jaswal} treats degrees six through eight. Our results are
independent of its conclusions.

The section formula in Theorem~\ref{main:genus} uses
Riemann--Hurwitz on a fixed finite model for all shear degrees.
This allows us to separate ramification from the loss of points
on the affine section. The missing points of index one do not
change the genus. They contribute to the mixed degree through
their pole orders and to the bounds in
Corollaries~\ref{cor:global}--\ref{cor:geometric}. Whether $V$ can
be nonempty remains open.

Sections~\ref{sec:exact}--\ref{sec:prelim} prove
Theorems~\ref{thm:normal}--\ref{main:gap}.
Sections~\ref{sec:mixed} and~\ref{sec:shear} prove
Theorem~\ref{main:degree} and the transformation law.
Section~\ref{sec:genus} proves Theorem~\ref{main:genus} and
the bounds for the original map.

\section{Exact \'etale correspondences}\label{sec:exact}

\subsection{Differential structure}
Let $S$ satisfy the assumptions of Section~\ref{sec:intro} on the
projections $p_i$, the area forms and the finite map $\pi=(t,s)$.
Since $S$ is smooth and affine, the algebraic de Rham complex of
global forms computes its de Rham cohomology. Thus exactness is
equivalent to $[\omega]=0$ in $H^1_{\mathrm{dR}}(S)$.

\begin{proposition}[Ramification of the coordinate projection]\label{prop:differential}
Unique regular functions $A,B,C,D$ on $S$ satisfy
\begin{equation}\label{eq:frame}
 \begin{pmatrix}\dd t\\ \dd u\end{pmatrix}=
 \begin{pmatrix} A&B\\ C&D \end{pmatrix}
 \begin{pmatrix}\dd s\\ \dd v\end{pmatrix},
 \qquad AD-BC=1 .
\end{equation}
The ramification divisor of $\pi$ is the zero divisor of $B$.
On the locus $B\ne0$, using $t,s$ as local coordinates, we have
\begin{equation}\label{eq:partial}
 \partial_t v=-\partial_s u=B^{-1},\qquad
 \partial_s v=-AB^{-1},\qquad \partial_t u=DB^{-1}.
\end{equation}
For a primitive $H$ of $\omega$, $\partial_s\partial_t H=-B^{-1}$.
\end{proposition}

\begin{proof}
The pairs of differentials are global frames of the cotangent
bundle because the projections are \et{}. Their transition matrix
has determinant one by \eqref{eq:area}. Taking the exterior product
of the first row with $\dd s$ gives
$\dd t\wedge\dd s=-B\,\dd s\wedge\dd v$. Since $\dd s\wedge\dd v$
never vanishes, this gives the scheme-theoretic ramification
divisor. Solving the first row for $\dd v$ and substituting in the
second gives
\[
 \dd v=B^{-1}(\dd t-A\,\dd s),\qquad
 \dd u=B^{-1}(D\,\dd t-\dd s).
\]
The last assertion follows from $\partial_tH=u$.
\end{proof}

\subsection{Connectedness of general sections}
A finite dominant morphism from a smooth surface to $\A^2$ is flat
by miracle flatness. Its degree is therefore
the length of every scheme-theoretic fiber. We also need control of
the constants in the function field of a section.

\begin{lemma}\label{lem:connected}
Let $S$ be a smooth irreducible affine surface and $f,g\in\OO(S)$.
If $(f,g)$ is finite and $\dd f$ is nowhere zero, then $\C(f)$ is
algebraically closed in $\C(S)$. The general fibers of $f$ are
smooth and geometrically integral. Moreover
\begin{equation}\label{eq:units}
 \OO(S)^*\cap\C(f)^*=\C^* .
\end{equation}
\end{lemma}

\begin{proof}
Let $D$ be the normalization of $\A^1$ in the relative algebraic
closure of $\C(f)$ in $\C(S)$. This is a finite extension since
$\C(S)$ is finite over $\C(f,g)$ and $g$ is transcendental over
$\C(f)$. Normality gives a morphism $h\colon S\to D$ with
$f=\rho h$, where $\rho\colon D\to\A^1$ is finite. The ring
$\OO(S)$ is finite over the intermediate ring $\OO(D)[g]$ and $g$
is transcendental over $\C(D)$. Hence $(h,g)$ is finite and dominant,
so $h$ is surjective. Any ramification point of $\rho$ would give
a zero of $\dd f$. The affine line has no nontrivial connected
finite \et{} cover, whence $\rho$ is an isomorphism.

In characteristic zero this proves geometric integrality of the
generic fiber. Geometric integrality spreads to an open subset of
the base, and smoothness follows from the differential criterion.
Finally, a zero or pole of a rational function of $f$ at a finite
value produces a zero or pole along the corresponding nonempty
fiber. This proves \eqref{eq:units}.
\end{proof}

\subsection{Traces and sublinear growth}
Write $\Tr_\pi$ for the trace on the finite locally free
$\C[t,s]$-algebra $\OO(S)$.

\begin{proposition}[Trace identities]\label{prop:trace}
Suppose that $|u|+|v|=O((1+|t|+|s|)^\alpha)$ with
$0\leq\alpha<1$. For each polynomial $P$ of total degree $j$,
\begin{equation}\label{eq:trace}
 \deg\Tr_\pi P(u,v)\leq\lfloor j\alpha\rfloor .
\end{equation}
In particular $\Tr_\pi u$ and $\Tr_\pi v$ are constant. If $S$
is invariant under exchange, these constants coincide, say with
value $c$. For any anti-invariant primitive $H$ one then has
$\Tr_\pi H=c(t-s)$.

For each $(t_0,s_0)$ over which $\pi$ is \et{}, summing over
$z\in\pi^{-1}(t_0,s_0)$ gives
\begin{equation}\label{eq:traceder}
 \sum_z\frac{1}{B(z)}=\sum_z\frac{A(z)}{B(z)}
             =\sum_z\frac{D(z)}{B(z)}=0 .
\end{equation}
\end{proposition}

\begin{proof}
The trace is a polynomial. Over the dense open set of reduced
fibers it is the sum of the values on the fiber, hence is
$O((1+|t|+|s|)^{j\alpha})$. Restriction to a general affine line
gives \eqref{eq:trace}. Exchange interchanges the two traces and
the base coordinates. On a small polydisk in the \et{} locus we can
differentiate the sum over local sheets. In particular
\[
 \dd\Tr_\pi H=(\Tr_\pi u)\,\dd t-(\Tr_\pi v)\,\dd s ,
\]
and anti-invariance removes the integration constant. Such a
primitive exists for every exact exchange-invariant correspondence,
by replacing a primitive $H$ with $(H-\tau^*H)/2$ for the exchange
$\tau$. Finally, differentiating the constant traces of $u,v$
and using \eqref{eq:partial} proves \eqref{eq:traceder}.
\end{proof}

\begin{remark}\label{rem:char}
For a linear combination of $u,v$, the coefficient of $T^{d-j}$
in its characteristic polynomial over $\C[t,s]$ has degree at most
$\lfloor j\alpha\rfloor$, where $d=\deg\pi$. It is, up to sign,
the $j$th elementary symmetric function on a general fiber, so the
same growth estimate applies. Under the weaker condition
\eqref{eq:growthfree} the corresponding bounds for traces and
coefficients are $j-1$ for $j>0$, by the little-$o$ estimate on
a general line. In Section~\ref{sec:shear} we obtain $\alpha=1/m$
for common shears of even degree $m$.
\end{remark}

\section{Classification by twice-punctured sections}\label{sec:twopunct}

\subsection{The generic fiber and the omitted graphs}
We prove Theorem~\ref{thm:normal} in the next four steps.
Lemma~\ref{lem:connected} applies to both $t$ and $s$.

Put $q=q_1$. We first describe the geometric generic fiber of
$t$. On its smooth completion the function $u$ has degree $q$ and can ramify only at
the two punctures. Riemann--Hurwitz gives
\[
 2g(\overline C)-2=-2q+(i_0-1)+(i_\infty-1)\leq-2 ,
\]
where $\overline C$ denotes this completion and $i_0,i_\infty$
are the two ramification indices. Consequently
$\overline C\simeq\PP^1$, both indices equal $q$ and
exactly one puncture lies over infinity. The other maps to the
unique omitted affine value $b_1(t)$. These computations can be
made over $\overline{\C(t)}$ since a smooth completion of the
generic fiber with its reduced boundary spreads out, after shrinking
the base, to smooth completions with finite \et{} boundary.

The unique pole is fixed under Galois conjugation.
The other puncture is therefore fixed by every
automorphism of $\Kbar$ over $\C(t)$. Its $u$-value is likewise
fixed, so $b_1\in\C(t)$. Write $b_1=Q_1/P_1$ in lowest terms, with $P_1$ monic.
The image of the \et{} map $(t,u)$ is open and misses the generic
point of the irreducible curve $P_1(t)u-Q_1(t)=0$. It therefore
misses the entire curve. Applying the same argument on the other
side produces units
\begin{equation}\label{eq:twoUnits}
 U_1=P_1(t)u-Q_1(t),\qquad U_2=P_2(s)v-Q_2(s)
       \quad\text{in }\OO(S)^* .
\end{equation}

Write $K_0=\C(t)$ and $\overline K_0=\Kbar$. By geometric
integrality the function field of the geometric generic fiber is
the compositum $\overline K_0\,\C(S)$. The original field $\C(S)$
embeds in this compositum. The two punctures are distinguished
by their $u$-values. On the completed geometric generic fiber the
divisor of $U_1$ is $q$ times their difference, so we can choose
a coordinate $z$ on $\Gm$ with $U_1=z^q$. Thus
\[
 \overline K_0\,\C(S)=\overline K_0(z),\qquad
 U_2=\lambda z^k,\quad \lambda\in\overline K_0^*,\quad k\in\Z .
\]
The second assertion uses the units of $\overline K_0[z,z^{-1}]$.
Now $U_2^q/U_1^k=\lambda^q$ lies in $\C(S)$ and is algebraic
over $K_0$. Lemma~\ref{lem:connected} puts it in $K_0$, and
\eqref{eq:units} makes it constant. Thus $\lambda\in\C^*$.
Dominance of $(s,v)$ gives $k\ne0$.

\subsection{Polynomiality of the omitted values}
To pass from monomials over $\overline K_0$ to global coordinates
we must first remove the denominators $P_1,P_2$. The area identity
does this by controlling the derivative of $s$ at fixed $z$.
We use absolute differentials over $\C$ in $\Kbar(z)$.
The elements $t,z$ form a transcendence basis and the extension
of $\C(t,z)$ is separable, so $\dd t,\dd z$ are a basis of
the space of differentials. This retains the variation of the
coefficients with $t$.

We next show that $P_2$ is constant. The restriction of $s$ is a
Laurent polynomial in $z$ with genuine poles at both ends, since
it gives a finite map $\Gm\to\A^1$. Write $a_0,a_\infty>0$ for
these pole orders. Extend $\partial/\partial t$ uniquely to
$\overline{\C(t)}$ and then to $\overline{\C(t)}(z)$ by keeping
$z$ fixed. The identities \eqref{eq:area} and \eqref{eq:twoUnits}
give
\[
 \frac{\dd t\wedge\dd U_1}{P_1(t)}
   =\frac{\dd s\wedge\dd U_2}{P_2(s)},\qquad
 \frac{q z^{q-1}}{P_1(t)}
   =\frac{\lambda k z^{k-1}}{P_2(s)}\,\partial_t s.
\]
Thus the derivative at fixed $z$ satisfies
\begin{equation}\label{eq:derivative}
 \partial_t s=\frac{q}{\lambda k P_1(t)}z^{q-k}P_2(s).
\end{equation}
Differentiating the coefficients of $s$ cannot increase either
pole order. With $h=\deg P_2$, comparison at $\infty$ and at $0$
in \eqref{eq:derivative} gives, respectively,
\begin{equation}\label{eq:orders}
 q+(h-1)a_\infty\leq k\leq q-(h-1)a_0 .
\end{equation}
If $h>0$ these bounds force $h=1$ and $k=q$. In that case
$U_2=\lambda U_1$ on $S$. By the
same inequalities with the two projections interchanged,
$\deg P_1\leq1$. We exclude the two possibilities for $P_1$.

If $P_1=1$ and $P_2(s)=s-\xi$, equation
\eqref{eq:derivative} gives $\partial_t(s-\xi)=(s-\xi)/\lambda$.
A nonzero Laurent coefficient $f$ of $s-\xi$ would satisfy
$f'/f=1/\lambda$. Take the norm from a finite extension of $\C(t)$
containing $f$. Its logarithmic derivative would be a nonzero
constant, whereas a rational logarithmic derivative tends to zero
at infinity.

If $P_1(t)=t-\eta$ and $P_2(s)=s-\xi$, divide $Q_i$ by $P_i$
to write
\[
 U_1=(t-\eta)\widetilde u+c_1,\qquad
 U_2=(s-\xi)\widetilde v+c_2,
\]
where $\widetilde u$ and $\widetilde v$ are obtained by subtracting
polynomials in $t$ and $s$ from $u$ and $v$. Surjectivity of
$(t,s)$ gives a point over $(\eta,\xi)$, hence $c_2=\lambda c_1$.
The remaining identity is
\[
 (s-\xi)\widetilde v=\lambda(t-\eta)\widetilde u .
\]
At every point over $(\eta,\xi)$ the two base parameters form a
regular sequence in either order by flatness. Reducing modulo
$s-\xi$ and modulo $t-\eta$ gives
$\widetilde u\in(s-\xi)$ and $\widetilde v\in(t-\eta)$.
All four coordinates of the point are determined. Moreover
$\dd t,\dd\widetilde u$ are independent, so $\dd t,\dd s$ are
independent there as well. The fiber consists of one reduced point,
forcing the degree to be one. This contradicts the two positive
pole orders of $s$ on the general $t$-section.

The comparison in \eqref{eq:orders} uses the derivatives of the
two units. Estimating the order of $P_2(s)v-Q_2(s)$ by the orders
of its summands at a puncture would leave open the possibility
of arbitrarily high cancellation.

We have proved $P_2=1$ and by symmetry $P_1=1$. After the two
coordinate changes, denote $U_1,U_2$ again by $u,v$. In
\eqref{eq:derivative} all Laurent coefficients of $s$ now have
zero derivative except the coefficient of $z^{q-k}$, whose
derivative is $q/(\lambda k)$. Integrating gives
\eqref{eq:normal} with $R\in\C[z,z^{-1}]$, since the constants
of $\overline{\C(t)}$ for $\partial_t$ are $\C$. Indeed an algebraic
function with zero derivative has zero differential on its smooth
projective model and is constant.

\subsection{Descent and the support of the Laurent polynomial}
We chose $z$ with $z^{q_1}=u$ over $\overline K_0$.
We now show that $z$ belongs to the original function field. Inside $\overline K_0(z)$,
the four generators $t,u,s,v$ of $\C(S)$ now lie in $K_0(z)$.
Since $u=z^{q_1}$, we have a tower
\[
 K_0(u)\subseteq\C(S)\subseteq K_0(z),\qquad
 [\C(S):K_0(u)]=q_1=[K_0(z):K_0(u)] .
\]
Thus $\C(S)=K_0(z)$, so $z$ itself belongs to $\C(S)$. Both $z$
and $z^{-1}$ are integral over $\OO(S)$ since $u$ is a unit.
Normality gives $\C[t,z,z^{-1}]\subseteq\OO(S)$, and the reverse
inclusion follows from the formulas for the four ambient
coordinates and closedness of $S$. Solving for $t$ gives
$\C(S)=\C(s,z)$, whence $q_2=|k|$.

Put $l=q_1-k$ and $c=q_1/(\lambda k)$. If $l\geq0$ and $R$
has no exponent larger than $l$, then along $z\to\infty$ the
choice $t=-R(z)/(cz^l)$ keeps $(t,s)$ bounded. If $l<0$ and $R$
has no positive exponent, $t=0$ does the same. These contradictions
give the bound on $j_+$. At zero the same argument with $z^{-1}$
gives the bound on $j_-$. In particular $R$ is nonzero.
Recall that $g=\gcd(q_1,q_2)$. For a primitive $g$th root $\zeta$ with $g>1$, the difference
$R(\zeta z)-R(z)$ cannot vanish on $\Gm$, since the points
$(t,z)$ and $(t,\zeta z)$ would then have identical ambient
coordinates. This difference is a Laurent monomial. It follows
that exactly one exponent is not divisible by $g$. Applying the
same test to all nonidentity $g$th roots shows that the exponent
is coprime to $g$.

\emph{Conversely,} the two strict bounds make
$z^{-j_-}(cz^l t+R(z)-s)$ a polynomial in $z$ of degree
$j_+-j_-$ with nonzero constant leading and trailing coefficients.
It presents $\C[t,z,z^{-1}]$ as a finite free algebra over
$\C[t,s]$ of that rank, by elimination of $s$. Let $A$ be the
subalgebra generated by the four displayed coordinates. Since
$\C[t,z,z^{-1}]$ is integral over $A$, the elements $u,v$ are
units in $A$ by lying over. Hence $z^{\pm g}\in A$, as well as
$R(z)=s-ctz^l$. When $g>1$, subtracting the terms with exponents
divisible by $g$ recovers a nonzero multiple of $z^j$ for an
exponent $j$ coprime to $g$. Choose nonnegative integers $a_\pm$ with
$a_\pm j\equiv\pm1\pmod g$. Multiplying $(z^j)^{a_\pm}$ by a
suitable power of $z^g$ gives $z^{\pm1}\in A$.
Thus the map is a closed immersion. The projection $(t,u)$ is
\et{}, and direct differentiation gives
$\dd s\wedge\dd v=\dd t\wedge\dd u$, so the second projection
is \et{} too. Both families are copies of $\Gm$ since $t$ can
be solved for in terms of $s,z$.

\subsection{Exactness and sharp degree bounds}\label{sec:free}
\begin{proof}[Conclusion of the proof of Theorem~\ref{thm:normal}]
Finally, subtracting a polynomial in the first coordinate from
the second changes the one-form by an exact differential. In
the normalized coordinates,
\[
 u\,\dd t-v\,\dd s
 =\dd\bigl((1-q_1/k)t z^{q_1}\bigr)-\lambda z^kR'(z)\,\dd z.
\]

The residue of the last term at zero is
$\lambda k[z^{-k}]R$, where $[z^j]R$ denotes the coefficient of
$z^j$. Every Laurent monomial differential except $z^{-1}\dd z$
has a Laurent polynomial primitive. This proves the exactness
criterion.
\end{proof}

\begin{proof}[Proof of Theorem~\ref{thm:free}]
First assume \eqref{eq:growthfree}. Before the coordinate changes
in Theorem~\ref{thm:normal} the two vertical functions are
$z^q+Q_1(t)$ and $\lambda z^k+Q_2(s)$. For fixed $z\ne0$, the
function $s$ is affine in $t$ with nonzero slope. Letting
$|t|\to\infty$ forces both $Q_i$ to be constant. We may therefore
work in the normalized coordinates without changing the growth
condition.

If $k=-q$, the strict bounds on the exponents give $j_+>2q$ and
$j_-<0$, hence $d\geq2q+2$. If $k=q$, take $t=0$ and let
$z\to\infty$. Then $s=R(z)$ and \eqref{eq:growthfree} gives
$j_+>q$. For $q>1$, at least one of the two end exponents is
divisible by $q$. If it is $j_+$ then $j_+\geq2q$, and otherwise
$j_-\leq-q$. In either case $d=j_+-j_-\geq2q+1$. For $q=1$,
exactness rules out $j_-=-1$, so $d\geq4$.

For every $q\geq2$ take
\[
       u=v=z^q,\qquad s=t+z^{2q}+z^{-1}.
\]
The only exponent not divisible by $q$ is $-1$, and the coefficient
at $-q$ vanishes. Theorem~\ref{thm:normal} gives an exact closed
surface of degree $2q+1$. The growth condition follows from
$|s|+|t|\geq|z^{2q}+z^{-1}|$. The example below gives the equality
case $q=1$.

We now assume free exchange, initially without the growth condition.

Exchange identifies the omitted graphs, so the changes in
Theorem~\ref{thm:normal} agree. Denote exchange by $\tau$ and use
the new coordinates. The identity $(\tau^*z)^q=\lambda z^k$
and $|k|=q$ imply $\tau^*z=\delta z^{\pm1}$ with
$\delta^q=\lambda$. If $k=-q$, take $z_0^2=\delta$. On $z=z_0$
the action on the $t$-line is $t\mapsto-t+R(z_0)$, since
$z_0^{2q}=\lambda$. This has a fixed point.

Hence $k=q$, so $\delta^2=1$. For $\delta=1$ we would have
$\lambda=1$, and applying $t\mapsto t+R(z)$ twice would force
$R=0$. Thus $\delta=-1$. If $q$ were even we would again have
$\lambda=1$, now with $R(-z)=-R(z)$. The exponents of both end
terms would be odd and hence neither would be divisible by $q$.
This contradicts condition (2) of Theorem~\ref{thm:normal}.
Consequently $q$ is odd, $\lambda=-1$, and $\tau^2=1$ gives
$R(-z)=R(z)$. The coefficient at exponent $-q$ vanishes, proving
exactness.

If \eqref{eq:growthfree} holds, the preceding argument gives
$j_+>q$ and the common coordinate change is a translation.
Both end exponents are even and $j_-<0$. For $q=1$ this gives
the bound immediately. For $q>1$ at least one of $j_+,j_-$
is divisible by $q$, hence by $2q$. In either case
$j_+-j_-\geq2q+2$.

For equality take
\begin{equation}\label{eq:example}
 R(z)=z^{2q}+z^{-2}.
\end{equation}
Since $q$ is odd, the two conditions of Theorem~\ref{thm:normal}
hold. The map $(t,z)\mapsto(-t+R(z),-z)$ realizes exchange and
has no fixed point on $\A^1\times\Gm$. Growth follows from
$|t|+|s|\geq|R(z)|$, since $|u|+|v|=2|z|^q$ is bounded for
bounded $z$ and $|R(z)|\sim |z|^{2q}$ at infinity.
\end{proof}

For $q=1$, the surface given by \eqref{eq:free} and \eqref{eq:example} is the graph on $\A^1\times\Gm$
of the involution
\[
 (t,u)\longmapsto(-t+u^2+u^{-2},-u).
\]
Its closed equations are $v=-u$ and $u^4-(t+s)u^2+1=0$.
A direct calculation gives the primitive
\[
 u\,\dd t-v\,\dd s
 =u\,\dd(u^2+u^{-2})=\dd\bigl(2u^3/3+2u^{-1}\bigr).
\]

\section{Keller correspondences and degree gaps}\label{sec:prelim}

The examples in \eqref{eq:exintro} have free exchange and finite
coordinate projection. A Keller correspondence has more structure.
The two plane function fields in $\C(W)$ extend the same target
field. This allows us to recover a point from one coordinate and
the common image, and to control the Laurent coefficients at
a puncture.

\subsection{Geometry of the correspondence}
The diagonal of the separated \et{} map $\sigma$ is both open and
closed in its self-fiber product. Thus $V$ is closed in $\A^4$, and
$p_1,p_2$ are \et{} by base change. In particular $V$ is smooth of
pure dimension two when nonempty, and its irreducible components
are disjoint. Both projections on any component are dominant since
they are open.

Inside $E=\C(W)$ the two subfields $L_i=p_i^*\C(x,y)$ contain the
same field $K$ of rational functions pulled back from the target of
$\sigma$. As $[L_i:K]=N$, the tower formula gives
$[E:L_1]=[E:L_2]$. Over a dense open set of the target $\sigma$ is
finite \et{} of degree $N$. Fixing the first entry of a pair there
leaves $N-1$ possibilities for the second. This proves all the
assertions about $q_W$ in the introduction.

We will use the following consequence of the constant Jacobian.
When making separate changes of coordinates on the two planes we
choose their Jacobian determinants to be equal, rescaling a
complementary coordinate if necessary.

\begin{lemma}[Exactness of Keller correspondences]\label{lem:exact}
There is a regular function $S$ on $V$ such that
\begin{equation}\label{eq:exact}
 y_1\,\dd x_1-y_2\,\dd x_2=\dd S,\qquad
 \dd x_1\wedge\dd y_1=\dd x_2\wedge\dd y_2 .
\end{equation}
For the same coordinates on both factors $S$ can be chosen
anti-invariant under exchange. The identities persist, with a
possibly different primitive, in any two polynomial coordinate
systems of equal Jacobian determinant.
\end{lemma}

\begin{proof}
The polynomial form $F\,\dd G+Jy\,\dd x$ is closed, so it equals
$\dd H$ for a polynomial $H$ by the polynomial Poincar\'e lemma.
Take $S=(H\circ p_1-H\circ p_2)/J$. For a change of variables
$(x,y)\mapsto(t,u)$ with determinant $a$, the form
$u\,\dd t-ay\,\dd x$ is closed on the affine plane. Applying the
same lemma on each factor proves the last assertion.
\end{proof}

In particular, on a section $x_1=t$ the differential
$y_2\,\dd x_2$ has zero residue at every point of its smooth
completion. In a local parameter $z$ such that $x_2=z^{-e}$, this
says that the coefficient of $z^e$ in $y_2$ vanishes.

The equality of fields in the next lemma is the plane case of
Formanek's theorem \cite[Theorem~2 and p.~370]{Formanek}.
For a monic first polynomial it also follows from the degree
calculation in \cite[Lemma~(20.5.3)]{Abh}.
Makar-Limanov \cite[Lemma~1, p.~458]{ML} proves the assertion
on every line of a fixed pencil. We give the same curve argument
for an arbitrary polynomial immersion.

\begin{lemma}[Recovery from one coordinate and the Keller image]\label{lem:line}
If $\gamma\colon\A^1\to\A^2$ is a polynomial immersion, then
$\sigma\circ\gamma$ is finite and birational onto its image. In particular,
for any polynomial coordinate $u$ of the source,
\begin{equation}\label{eq:primitive}
 \C(F,G,u)=\C(x,y).
\end{equation}
\end{lemma}

\begin{proof}
The two component polynomials of $\sigma\circ\gamma$ have no
common critical point. A nonconstant component makes the
parameter integral over the image ring, proving finiteness.
The normalization of the projective image
is a rational curve, by L\"uroth's theorem. Its points above the
line at infinity have preimages only at $\infty\in\PP^1$, so there
is just one such point. Taking it as infinity realizes the map to
the normalization as a polynomial $h$ and both component functions
as polynomials in $h$. If $\deg h>1$, a zero of $h'$ is a common
critical point. The same proof over an algebraic closure of
$\C(u)$ applies to the geometric generic coordinate line, proving
\eqref{eq:primitive} by preservation of the degree under extension
of the constant field.
\end{proof}

\subsection{Punctures and rigidity}
The two planes may carry separate polynomial coordinate systems.
In the next lemma $x_i,y_i$ refer to the chosen coordinates on
the $i$th plane.

\begin{lemma}[Nonfiniteness of the plane projections]\label{lem:notfinite}
Neither $p_i|_W$ is finite. If $(x_1,x_2)$ is finite, the general
fiber of each $x_i$ has at least two punctures.
\end{lemma}

\begin{proof}
If $p_1$ is finite, it is an isomorphism since $\A^2$ has no
nontrivial connected finite \et{} cover. Then $T=p_2p_1^{-1}$ is
a polynomial map with $\sigma T=\sigma$. Its action on the function
field belongs to the finite group $\Aut_K\C(x,y)$, so $T$ has finite
order. Every power of $T$ agreeing with the identity at one point
agrees everywhere, by the open and closed diagonal. Thus the cyclic
group generated by $T$ acts freely. Its order divides
$\chi_c(\A^2)=1$, by multiplicativity of the compactly supported
Euler characteristic under finite coverings. This forces $T=1$,
contrary to \eqref{eq:V}. The other projection is treated in the
same way.

Now suppose $(x_1,x_2)$ is finite. A general section $C$ given by
$x_1=t$ is integral by Lemma~\ref{lem:connected}. The function
$y_1$ on $C$ is \et{} of degree $q$, as is seen by intersecting
the finite \et{} locus of $p_1$ with a general line. If $C$ had
only one puncture, it would be a pole of $y_1$, making
$y_1\colon C\to\A^1$ finite. Thus $q=1$ and this map would be an
isomorphism. By Zariski's Main Theorem,
$p_1$ identifies $W$ with an affine open set of $\A^2$. Its
complement misses a general vertical line, so every curve in the
complement is vertical. Surjectivity of $x_1$ excludes any such
curve. Regular functions extend across a finite subset of the
normal plane, so affineness gives $W=\A^2$ under $p_1$, a
contradiction. Interchanging the two entries proves the assertion
for $x_2$.
\end{proof}

\begin{corollary}[Two-puncture rigidity]\label{thm:two}
On a component $W$ take polynomial coordinates $(t,u)$ and $(s,v)$
on the first and second planes with equal Jacobian determinant.
If $(t,s)$ is finite and both general sections have two punctures,
then $q=1$.
\end{corollary}

\begin{proof}
By Lemma~\ref{lem:exact}, Theorem~\ref{thm:normal} applies with
$q_1=q_2=q$. In the new coordinates we have $v=\lambda u$ or
$v=\lambda/u$. Hence $v\in\C(t,u)$. By Lemma~\ref{lem:line},
$v$ and the common $\sigma$-value generate the field of the
second plane. Thus $\C(W)=\C(t,u)$, proving the claim.
\end{proof}

The degree-four example \eqref{eq:example} for $q=1$ cannot be the
full off-diagonal correspondence of a Keller map, by Theorem~\ref{main:gap}.
For odd $q>1$, none of the surfaces \eqref{eq:example} can even
be a component of such a correspondence, by
Corollary~\ref{thm:two}. The obstruction in that corollary is the
recovery of the second point from one coordinate and the common
polynomial image.

\subsection{The order of a pole on a section}
In the coordinates of Theorem~\ref{main:gap}, write
$(t,u)=(X_1,Y_1)$ and $(s,v)=(X_2,Y_2)$, and denote the Keller
map in these coordinates by $\Sigma$. Let
$C$ be a general $t$-section, $\overline C$ its smooth completion,
and $r$ its number of punctures. At a puncture $P$ put
\[
 a_P=-\ord_P s,\qquad n_P=\max(0,-\ord_P u).
\]
Finiteness of $(t,s)$ gives $a_P>0$. By \eqref{eq:little},
$a_P\geq n_P+1$ and $\max(0,-\ord_P v)<a_P$.
The functions $s$ and $u$ have degrees $d_W$ and $q$ on $\overline C$,
respectively. Consequently
\begin{equation}\label{eq:poles}
 d_W=\sum_P a_P\ \geq\ \sum_P n_P+r=q+r .
\end{equation}
The same inequality holds for an $s$-section.

We use these orders also on the geometric generic $t$-section over
$k=\Kbar$. Indeed, after a finite base change separating the
punctures and shrinking the base, the boundary sections are disjoint
and the leading Laurent coefficients along each are nonzero.
Thus the same orders occur on general complex fibers. We extend the
derivation $\partial_t$ to $k$ and use it coefficientwise on $k((x))$
with $\partial_t x=0$ whenever $x$ is a local parameter.

We state the local argument so that it also applies to independent
directions in Section~\ref{sec:genus}. We allow two polynomial
coordinate systems $(t,u),(s,v)$ of equal Jacobian determinant
with $(t,s)$ finite. Denote the expressions for the Keller map by
$\Sigma_1,\Sigma_2$, respectively.

\begin{lemma}[A simple pole]\label{lem:simplepole}
Let $P$ be a puncture of the geometric generic $t$-section where
$u$ is regular, $s$ has a simple pole and $v$ has at most a simple
pole. Then $\lambda=(v/s)(P)$ belongs to $\C$, and the differentials
of $u$ and $v-\lambda s$ on the completed curve vanish at $P$.
In particular $u$ ramifies there.
\end{lemma}

\begin{proof}
Use $x=1/s$ as a uniformizer. For a component $H$ of $\Sigma_2$
of total degree $d>0$, write $H_d$ for its top homogeneous part.
Since $\Sigma_2(s,v)=\Sigma_1(t,u)$ is regular, the coefficient
of $x^{-d}$ in $H(s,v)$ gives $H_d(1,\lambda)=0$. This is a
nonzero polynomial equation over $\C$. Thus $\lambda\in\C$.
Replacing $v$ by the regular function $v-\lambda s$ and adjusting
$\Sigma_2$ accordingly preserves the area identity and exactness.
Denoting the new coordinate again by $v$, we expand
\[
 u=u_0+u_1x+O(x^2),\qquad
 v=b_0+b_1x+b_2x^2+O(x^3),\qquad u_j,b_j\in k .
\]
At least one component of $\Sigma_2(s,v)$ has positive $s$-degree,
say $H(s,v)=\sum_{j=0}^a H_j(v)s^j$ with $a>0$ and $H_a\ne0$.
Since $\Sigma_2(s,v)=\Sigma_1(t,u)$ is regular at $P$, the coefficient
$H_a(b_0)$ of $x^{-a}$ vanishes. Hence $b_0\in\C$.
By Lemma~\ref{lem:exact}, the restriction of $v\,\dd s$ to the
curve is exact, so $0=\Res_P(v\,\dd s)=-b_1$.

Now apply the two commuting derivations $\partial_t,\partial_x$ to
the area identity \eqref{eq:area} in $k((x))$. Since $s=x^{-1}$,
\[
 \partial_x u=x^{-2}\partial_t v,\qquad u_1=\partial_t b_2 .
\]
If $u_1\ne0$, then $\partial_t b_2\ne0$. Since $\C$ is
algebraically closed, $b_2$ is transcendental over $\C$. Only this
one coefficient is needed. Consider
the two Laurent polynomials
\[
                 \Sigma_2(x^{-1},b_0+x^2Y)\in\C[x,x^{-1},Y]^2 .
\]
If either had a negative lowest power $x^j$, its nonzero coefficient
$A(Y)\in\C[Y]$ would satisfy $A(b_2)\ne0$. Substitution of
$Y=(v-b_0)/x^2=b_2+O(x)$ would keep this pole, contradicting
regularity of $\Sigma_1(t,u)$. Thus both expressions belong to
$\C[x,Y]$. At $Y=0$ they also belong to $\C[x^{-1}]$, so
$\Sigma_2(s,b_0)$ is constant in $s$. This contradicts the
\et{} hypothesis. Hence $u_1=b_1=0$, as required.
\end{proof}

Under the growth condition of Theorem~\ref{main:gap},
$a_P=1$ already implies that $v$ is regular. In this application
$\lambda=0$, so both $\dd u$ and $\dd v$ vanish at the puncture.

\subsection{Proof of Theorem~\ref{main:gap}}
By Lemma~\ref{lem:notfinite} both pencils have at least two
punctures on their general members. If $d_W\leq q+2$, then
\eqref{eq:poles} forces exactly two on each side. Exactness and
Theorem~\ref{thm:free}(1) give
$d_W\geq\max\{4,2q+1\}>q+2$, a contradiction.

Suppose next that $q>1$ and $d_W=q+3$. Both pencils have at most
three punctures. By Corollary~\ref{thm:two} one of them has three.
Interchanging the roles of the two projections if necessary, take
it to be the $t$-pencil. Work on its geometric generic member.
If $u$ had three poles then $u\colon C\to\A^1_k$ would be finite
\et{}, which is impossible. If it had two poles, their contribution
to ramification would be $q-2$ and the remaining puncture would
contribute at most $q-1$. There is no ramification on $C$, so
Riemann--Hurwitz would give $2g(\overline C)-2\leq-3$.

Thus $u$ has a unique pole $P_\infty$ of order $q$ and the two
other punctures $P_1,P_2$ lie over finite values. Equality in
\eqref{eq:poles} gives $a_{P_1}=a_{P_2}=1$ and $a_{P_\infty}=q+1$.
If $e_1,e_2$ are the two finite ramification indices of $u$ at
these punctures, Riemann--Hurwitz gives
\[
  2g(\overline C)-2=-2q+(q-1)+(e_1-1)+(e_2-1),
  \qquad e_1+e_2=q+1+2g(\overline C).
\]
Since $e_1+e_2>q$, the two punctures have distinct $u$-values.
Write $v=Au+B$, with $A,B\in k$, for the line through their two
images in the $(u,v)$-plane, and put $h=v-Au-B$. Lemma~\ref{lem:simplepole}
shows that $h$ vanishes to order at least two at each $P_i$.
Its only possible pole is at $P_\infty$, of order at most $q$.

The function $h$ is nonzero. Indeed, by Lemma~\ref{lem:line}
the coordinate $s$ is rational in $v$ and the common image $\Sigma(s,v)=\Sigma(t,u)$.
This identity holds in $\C(W)$ by dominance of the second projection
and hence also on the geometric generic fiber. Thus $k(C)=k(u,v)$.
If $h$ were zero we would have $k(C)=k(u)$, contrary to $q>1$.
Comparing zeros and poles of $h$ gives $q\geq4$. This proves the
claimed improvement for $q=2,3$.

Summing the componentwise inequalities and using
$\sum_W q_W=N-1$ gives $d\geq N-1+3\kappa+\kappa_{23}$. The exchange involution acts freely on the
support of the fiber over $(c,c)$ and preserves its local lengths.
Finite flatness gives $2\mid d$.

If $d=4$, there is only one component, $q=1$ and $N=2$.
For completeness, a quadratic extension of $\C(F,G)$ has the form
$\C(F,G)(\sqrt{h(F,G)})$ with $h$ a nonconstant square-free
polynomial, after removal of square factors. Then $h(F,G)$ is a
square in $\C(x,y)$, hence a square in $\C[x,y]$ by normality.
It is nonconstant and its zero scheme is reduced by \et{} base
change from the reduced curve $h=0$, a contradiction. This proves $d\geq6$
without the lower bound on $N$ from the literature.
\hfill$\square$

\section{The degree valuation and the diagonal at infinity}\label{sec:mixed}

\subsection{The index of the degree valuation}
The following observation is a form of the ramification formula in
codimension one, cf.\ \cite[Proposition~20.2]{Kollar}. In the plane
case the divisibility also follows from the transformation rule for
Borisov's augmented canonical labels \cite[pp.~693, 695]{Borisov}.
The degree valuation $\nu$ restricts to a valuation centered at
infinity since $\nu(F)=-\deg F<0$. Its label $-2$ is the product
of the label of the restricted valuation and the ramification index. We give a direct proof
that works in every dimension.

\begin{proposition}[Degree valuation in arbitrary dimension]\label{prop:dim}
Let $\Phi=(F_1,\ldots,F_n)\colon\A^n\to\A^n$ be a polynomial
map over $\C$ with nonzero constant Jacobian. Then
\begin{equation}\label{eq:ndim}
 e=\gcd\{\deg H(F_1,\ldots,F_n)\mid
          H\in\C[T_1,\ldots,T_n]\setminus\C\}
 \quad\text{divides }n.
\end{equation}
\end{proposition}

\begin{proof}
Put $L_0=\C(x_1,\ldots,x_n)$, $K=\C(F_1,\ldots,F_n)$ and let
$\nu$ be the valuation of the hyperplane at infinity. The Jacobian
hypothesis gives algebraic independence of the $F_j$, so $L_0/K$
is finite. We have $\nu(K^*)=e\Z$ by taking quotients of polynomials.
In the coordinates
\[
 r=x_1^{-1},\qquad w_j=x_j/x_1\quad(2\leq j\leq n)
\]
the residue field $\C(w_2,\ldots,w_n)$ is finite over the residue
field of $\nu|_K$. Indeed, lifts of independent residue classes are
$K$-linearly independent, as one sees by dividing a putative relation
by a coefficient of least valuation and reducing.

Choose $a\in K$ of value $e$ and $h_2,\ldots,h_n\in K$ of value
zero whose residues form a transcendence basis of the smaller
residue field over $\C$. Write $a=r^e(a_0+O(r))$ and
$h_j=h_{j,0}+O(r)$. The residues $h_{j,0}$ are also a transcendence
basis of $\C(w_2,\ldots,w_n)$, so by separability
$\det(\partial h_{j,0}/\partial w_k)\ne0$. Relative to
$\Omega=\dd r\wedge\dd w_2\wedge\cdots\wedge\dd w_n$ we obtain
\[
 \dd a\wedge\dd h_2\wedge\cdots\wedge\dd h_n
  =r^{e-1}\left(ea_0\det\left(\frac{\partial h_{j,0}}{\partial w_k}\right)
            +O(r)\right)\Omega .
\]
The left side is also $B\,\dd F_1\wedge\cdots\wedge\dd F_n$
for $B\in K^*$, since these are top forms over $K$.
Writing $J_\Phi$ for the Jacobian determinant gives
\[
 \dd F_1\wedge\cdots\wedge\dd F_n=-J_\Phi r^{-(n+1)}\Omega .
\]
Thus $e-1=\nu(B)-(n+1)$ and $e$ divides $\nu(B)=e+n$.
\end{proof}

In particular $e_\infty\in\{1,2\}$ in the plane. To determine
which value occurs we first compute the mixed degree using two
independent directions and then study the germ when they coincide.

\subsection{Mixed degrees and independent directions}
Let $D=\deg F$ and let $F_D$ denote its top homogeneous part. Choose
directions $A_1,A_2$ on $L$ with $F_D(A_i)\ne0$ and
$(A_1,A_2)\notin\Wbar$. Such pairs form a dense open set, since
$\Wbar\setminus W$ has dimension at most one. Write $(t,u)$ and
$(s,v)$ for linear coordinates of determinant one on the two
planes, with the $t$- and $s$-fibers pointing in these directions.

\begin{proposition}\label{prop:mixed}
The map $(t,s)$ is finite of degree $b_W$, and $b_W\geq q_W+2$.
Let $H$ be an irreducible equation of $\sigma(\ell)$ for a general
affine line $\ell$ in the source. Then
\[
 \deg H(F,G)=1+\sum_W b_W\ \geq\ N+2\kappa .
\]
\end{proposition}

\begin{proof}
An unbounded sequence on which $t$ and $s$ remain bounded must
escape on both factors. Indeed, if the first entry escapes then
$|F(p_1)|\to\infty$ since $F_D(A_1)\ne0$, and the same argument
applies to the second entry. The limiting pair of directions would
be $(A_1,A_2)$, contrary to the choice. This proves properness,
hence finiteness since the morphism is affine. Here and below
analytic properness and algebraic properness agree for morphisms
of complex varieties. Equivalently, one can close the graph in
$\Wbar\times\A^2$ and use the absence of boundary points over the
finite target. The two projective line conditions have no common point on the
boundary. A pair with both entries at infinity would be $(A_1,A_2)$,
and a pair with only one entry there is excluded by homogenizing
$F(p_1)=F(p_2)$ and using $F_D(A_i)\ne0$. The intersection number
$b_W$ is therefore the affine degree.

On a general section $t=t_0$ let $a_P,n_P$ have the meaning in
\eqref{eq:poles}. At every puncture $v$ has pole order at most
$a_P$. Otherwise the second entry would approach $A_2$ and its
$F$-value would diverge. The first entry would then approach $A_1$,
which is excluded. If $n_P>0$, the pole order of $F(p_1)$ is
$Dn_P$ and that of $F(p_2)$ is at most $Da_P$. Hence $a_P\geq n_P$.
At least one $n_P$ is zero. Indeed, if all punctures were poles of
$u$, the \et{} map $u$ would be finite, forcing the section to be
$\A^1$, contrary to Lemma~\ref{lem:notfinite}. Thus $b_W\geq q+1$.

If $b_W=q+1$, there is exactly one puncture with finite $u$.
For a finite map of degree $q$ to $\PP^1$ having $j$ poles, the
total ramification at those poles is $q-j$. Here the single other
puncture contributes at most $q-1$, and there is no ramification
on the affine section. Therefore
\[
 2g-2\leq-2q+(q-j)+(q-1)=-j-1 .
\]
It follows that $j=1$, so there are two punctures. The same
reasoning on the other side allows us to apply
Corollary~\ref{thm:two}, giving $q=1$ and $b_W=2$.

In this case both projections are open immersions. On the general
$t$-section, isomorphic to $\Gm$, the two poles of $s$ are simple
and the poles of $v$ are bounded by those of $s$. Thus
\[
 (s,v)=\mathbf a z+\mathbf b+\mathbf c z^{-1},
 \qquad \mathbf a,\mathbf c\in\C^2\setminus\{0\}.
\]
The residue of $v\,\dd s$ at zero is $\det(\mathbf a,\mathbf c)$,
which vanishes by Lemma~\ref{lem:exact}. The displayed map then
factors through the degree-two function $z+\lambda z^{-1}$
for some $\lambda\ne0$, contradicting injectivity of $p_2$.

We now compute the degree of the pullback of the image of a line.
The restriction of $\sigma$ to $\ell$ is finite onto its image,
since a nonconstant polynomial in one variable gives a finite
map to $\A^1$. It is birational by Lemma~\ref{lem:line}. In the
inverse image of the curve $\sigma(\ell)$, the line $\ell$ accounts
for the diagonal. All other curves are the closures of the images
under $p_2$ of $W\cap p_1^{-1}(\ell)$. Choose the two directions
simultaneously for the finitely many components. Each of these
sections is integral by Lemma~\ref{lem:connected} and the
finiteness just proved. Each curve in the inverse image
dominates $\sigma(\ell)$ by quasi-finiteness of $\sigma$. We may
therefore work away from the finitely many points where the normalization
$\ell\to\sigma(\ell)$ fails to be an isomorphism. The first entry
on $\ell$ is then unique. This proves distinctness of the image curves
and birationality of the maps to them. Intersecting with an
independent general line gives degree $b_W$ for each image. The
pullback divisor is reduced because $\sigma$ is \et{}.
\end{proof}

\subsection{Local branches over a common direction}
Return to the same linear coordinates on both factors. For the
moment take any $A=[1:0:0]$ with $F_D(A)\ne0$, and rescale $F$ to
have $F_D(1,0)=1$, adjusting $J$ accordingly. A neighborhood of
$A$ has coordinates
\[
 r=1/x,\qquad w=y/x .
\]
Set $f(r,w)=r^D F(1/r,w/r)$, so $f(0,0)=1$. Take the branch
$T=F^{1/D}$ with $T/x\to1$. Then
$(\rho,u)=(1/T,y/T)=f(r,w)^{-1/D}(r,w)$ has identity differential
at the origin. In these analytic coordinates we have
\[
 x=T h(u,\rho),\qquad y=Tu,\qquad h(0,0)=1 ,
\]
where $h$ is holomorphic by the implicit function theorem applied
to $T^{-D}F(Th,Tu)=1$. Its derivative with respect to $h$ at
$(h,u,\rho)=(1,0,0)$ is $D$.

\begin{lemma}[A local equation at infinity]\label{lem:local}
In these coordinates there are a convergent Laurent series $C(T)$
at infinity, with finite polynomial part, and a holomorphic function
$K(u,\rho)$ such that
\begin{equation}\label{eq:local}
 G(Th(u,\rho),Tu)= C(T)+T^{2-D}K(u,\rho),\qquad
 K(0,\rho)=0,\quad K_u(0,0)=J/D.
\end{equation}
For $\zeta^D=1$, put
\[
 E_\zeta(\rho)=T^{D-2}\bigl(C(T)-C(\zeta T)\bigr).
\]
The local branches of the closure of $V$ through $(A,A)$ are
smooth graphs over the first plane, one for each $\zeta\ne1$ such
that $E_\zeta$ is holomorphic at zero and $E_\zeta(0)=0$. The
induced map of directions on such a graph has derivative
$\zeta^{-2}$ at $A$.
\end{lemma}

\begin{proof}
At fixed $T$ we have $F_x x_y+F_y=0$, and hence
\[
 \left.\frac{\partial G}{\partial y}\right|_{T}
  =G_y-G_x\frac{F_y}{F_x}=\frac{J}{F_x}.
\]
Write $F_x(Th,Tu)=T^{D-1}U(u,\rho)$, with $U(0,0)=D$. Integration
in $u$ gives \eqref{eq:local} with
\[
 C(T)=G(Th(0,1/T),0),\qquad
 K(u,\rho)=\int_0^u\frac{J}{U(a,\rho)}\,\dd a .
\]
This use of integration is local on a small disk where $U$ is a
unit.

For two affine points tending to $(A,A)$, equality of their first
values gives $T_2=\zeta T_1$. Fix such a root and write $T_1=T$,
$\rho=1/T$. Equality of their second values is precisely
\begin{equation}\label{eq:graph}
 \zeta^{2-D}K(u_2,\rho/\zeta)
      =K(u_1,\rho)+E_\zeta(\rho).
\end{equation}
Along a sequence approaching $(A,A)$ the two $K$-terms tend to
zero. The meromorphic function $E_\zeta$ must therefore be
holomorphic and vanish at zero. Conversely under this condition
the implicit function theorem solves \eqref{eq:graph} uniquely
for $u_2$ near zero as a holomorphic function of $(u_1,\rho)$.
The graph has $\rho_2=\rho/\zeta$ and contains a dense open set of
affine pairs. For $\zeta=1$ it is the diagonal. For all other roots
it lies in the closure of $V$, since $T_2\ne T_1$ off the
boundary.

For completeness, for each root failing the condition on
$E_\zeta$, \eqref{eq:graph} excludes a whole neighborhood of
$(A,A)$ for that root. There are only finitely many roots, so we
can shrink once to cover all affine solutions by the graphs above.
Each irreducible component of the reduced algebraic closure of $V$
is a surface, with boundary of dimension at most one. Its analytic
germs are pure of dimension two. Hence no analytic branch lies in
the boundary and the affine part is dense in each branch. The
finite union of graphs is closed locally, and distinct roots give
distinct graphs since $\rho_2=\rho/\zeta$. This proves completeness.
Differentiation at $\rho=u_1=0$ gives
$\partial u_2/\partial u_1=\zeta^{D-2}=\zeta^{-2}$, as claimed.
\end{proof}

\begin{proposition}[The exceptional branch]\label{prop:minus}
For $A$ outside a finite subset of $L$, there is at most one
off-diagonal branch through $(A,A)$. If present it belongs to a
unique $W$, has $\zeta=-1$, and in the affine coordinates has the
expansion
\begin{equation}\label{eq:expansion}
 \begin{split}
 x_2&=-x_1+\alpha+O(w)+O(r),\\
 y_2&=-y_1+\beta+O(w^2)+O(r),
 \end{split}
 \qquad r=1/x_1,\quad w=y_1/x_1 .
\end{equation}
Here $\alpha,\beta$ are constants, and both sums $x_1+x_2$ and
$y_1+y_2$ extend holomorphically to this branch at $(A,A)$.
\end{proposition}

\begin{proof}
The intersection of the closure of $V$ with $L\times L$ has
dimension at most one. Discard the zeros of the two leading forms
on $L$, and the finitely many points where a component of this
intersection other than the diagonal of $L$ meets that diagonal.
The excluded set is finite since there are finitely many components,
and any proper closed subset of the projective curve $\Delta_L$ is
finite. This choice depends only on the original map.
Each off-diagonal graph of Lemma~\ref{lem:local} at such a pair $(A,A)$
must induce the identity on an open neighborhood in $L$. Indeed,
its restriction to $\rho=0$ varies with $u_1$ and is contained
in the intersection just described. Its derivative is therefore
one. Since $\zeta^{-2}=1$ and $\zeta=1$ gives the diagonal,
we must have $\zeta=-1$. There is at most one such graph. Its
affine part is a product of a disk and a punctured disk in
$(u_1,\rho)$, with $\rho\ne0$. It lies in one of the disjoint
open and closed components of $V$. Since no component has a
branch supported on the boundary, this component is unique.
Exchange preserves the germ and hence the component. Along the graph the leading vectors are opposite, so
the nonvanishing of both leading forms at $A$ and equality of both
values force both degrees to be even.

On $\rho=0$ the identity on directions means $u_2=u_1$, as $u$
is the same local parameter on both copies of $L$. Since
$T_2=-T_1$, the expressions
\[
 T_1(u_1-u_2),\qquad
 T_1\bigl(h(u_1,\rho)-h(u_2,-\rho)\bigr)
\]
are holomorphic. In the variables $(r,w)$ write these extensions as
\[
 x_2=-x_1+A(w)+r A_1(r,w),\qquad
 y_2=-y_1+B(w)+r B_1(r,w).
\]
The determinant of this graph map in $(x_1,y_1)$ is one by
\eqref{eq:exact}. Using
$\partial_{x_1}=-r^2\partial_r-rw\partial_w$ and
$\partial_{y_1}=r\partial_w$, its expansion is
\[
 1+r\bigl(wA'(w)-B'(w)\bigr)+O(r^2).
\]
Thus $B'(w)=wA'(w)$, so in particular $B'(0)=0$. This proves
\eqref{eq:expansion} with $\alpha=A(0)$ and $\beta=B(0)$.
\end{proof}

The absence of the linear term in the second line of
\eqref{eq:expansion} determines the constant in the non-proper
value line, including for quadratic shears. The argument also
shows that the exceptional component, if it exists, is the same
for every general direction. Indeed, containing a nonempty open
part of the diagonal of $L$ is equivalent to containing it all.

\begin{corollary}[A finite test at infinity]\label{cor:test}
In the coordinates of Lemma~\ref{lem:local} at a general $A$, write
$C(T)=\sum_{j\leq j_0} c_j T^j$. A component with $\eps_W=1$
exists if and only if $D$ is even and $c_j=0$ for every odd
$j\geq2-D$.
\end{corollary}

\begin{proof}
For $D$ even the condition on $E_{-1}$ is precisely the stated
vanishing by comparison of Laurent coefficients. Apply
Lemma~\ref{lem:local} and Proposition~\ref{prop:minus}.
\end{proof}

\subsection{Computing the total mixed degree on one line}

\begin{proposition}[The Laurent sum]\label{prop:Laurentcount}
Equations \eqref{eq:weights}--\eqref{eq:sumweights} hold, with
the same sum for every choice of the $D$th root. The equality
$\mathcal I=1$ holds precisely for automorphisms. Moreover
\begin{equation}\label{eq:parity}
 \sum_W\eps_W=
 \begin{cases}
  0&\text{if }\mathcal I\text{ is odd},\\
  1&\text{if }\mathcal I\text{ is even}.
 \end{cases}
\end{equation}
\end{proposition}

\begin{proof}
Use the local coordinates of Lemma~\ref{lem:local} about a general
direction $A$. An affine line through a nearby direction can be
written $y=ax+b$. On it, the variable $u=y/T$ satisfies
\[
 u=a h(u,\rho)+b\rho .
\]
For small $a$ this has a holomorphic solution with $u=u(a)+O(\rho)$
and $u'(0)=1$ for the function $a\mapsto u(a)$. By
\eqref{eq:local} the coefficients above exponent $2-D$ in the
expansion of $G$ on this line are exactly those of $C(T)$.
Changing the root $T$ multiplies each coefficient by a root of
unity and preserves \eqref{eq:weights}. In particular the
coefficients used there can be read from any one of these lines.
The same argument works about every general direction, or one
may take the chosen line itself to be $y=0$ by an affine change
of coordinates.

The pairs of slopes used below can be taken in an arbitrarily
small disk about zero. Each nonvanishing condition on a leading
coefficient will remove a proper analytic subset of the product
of the disks. Their finite union has empty interior. The remaining
open set meets the dense Zariski open set of pairs of independent
directions in Proposition~\ref{prop:mixed}.

Take two independent general lines $\ell_i$ of small distinct
slopes $a_i$ and parametrize them by their $x$-coordinates $X_i$.
Let $F_i,G_i$ be the restrictions in these parameters, and put
$E=\deg G$. In the projective plane with affine coordinates
$(X_1,X_2)$ intersect the closures of
\begin{equation}\label{eq:twolines}
 F_1(X_1)-F_2(X_2)=0,\qquad G_1(X_1)-G_2(X_2)=0 .
\end{equation}
The degrees are $D,E$. The affine intersection consists, with
multiplicity, of $1+\sum_W b_W$ points by
Proposition~\ref{prop:mixed}. Indeed the single diagonal point is
simple because the two lines are transverse and $\sigma$ is
\et{}. The off-diagonal scheme is the disjoint union of the line
sections of the $W$'s. Thus the curves have no common component.

Use the chart $z=1/X_1$, $v=X_2/X_1$ at infinity. Write
$T_i=F_i^{1/D}=d_iX_i+O(1)$ with the branches chosen above,
so $d_i^D=F_D(1,a_i)\ne0$. At $z=0$ the first homogenized
equation reads
\[
                d_1^D-d_2^D v^D=0 .
\]
All $D$ roots $v=\zeta d_1/d_2$ are simple. They account for
all directions, since the leading form does not vanish at
$[0:1:0]$. Thus $z$ is a uniformizer on each branch. On its
punctured disk $T_2/T_1$ takes values in the $D$th roots of
unity and tends to $\zeta$, so $T_2=\zeta T_1$ identically.
Putting $T=T_1=d_1/z+O(1)$ gives
\begin{align*}
 G_1-G_2={}&C(T)-C(\zeta T)\\
 &+T^{2-D}\bigl(K(u(a_1),0)-\zeta^{2-D}K(u(a_2),0)
                                  +O(T^{-1})\bigr).
\end{align*}
When the first line has a nonzero term above exponent $2-D$, the
highest such exponent is $h_\zeta$. Otherwise the coefficient
at $2-D$ in the full difference is nonzero for general independent
slopes. Indeed $a\mapsto K(u(a),0)$ has derivative $J/D\ne0$
at zero, and only finitely many $\zeta$ are involved. This proves
that the highest exponent is always $h_\zeta$, even when it is
negative. The second local equation is $z^E(G_1-G_2)$.
Its order is $E-h_\zeta$ even if $G_1-G_2$ has a zero at infinity.
Order zero means that the branch contributes no intersection.
B\'ezout's theorem now gives
\[
 1+\sum_W b_W=DE-\sum_{\zeta^D=1}(E-h_\zeta)
             =\sum_{\zeta^D=1} h_\zeta .
\]
Proposition~\ref{prop:mixed} proves the equality with $\deg H(F,G)$.

For the parity assertion pair $\zeta$ with $\zeta^{-1}$, which
has the same weight. We have $h_1=2-D$. For odd $D$ this leaves
an odd total and no exceptional component. For even $D$ the other
unpaired term $h_{-1}$ is either odd or equal to $2-D$.
The second alternative is equivalent to $\sum_W\eps_W=1$ by
Corollary~\ref{cor:test}, since $2-D$ is even.

Finally, $\mathcal I=1$ means that $V$ is empty. In this case
$N=1$, so $\sigma$ is a birational \et{} map and hence an open
immersion. Its image misses no curve, since a nonconstant
polynomial pulled back under a dominant map remains nonconstant
and has a zero on the affine plane. As in
Lemma~\ref{lem:notfinite}, normality and affineness now imply
surjectivity. The converse is immediate.
\end{proof}

\subsection{The exceptional valuation}

\begin{theorem}[Geometry of the exceptional valuation]\label{prop:valuation}
For a plane Keller map the following are equivalent.
\begin{enumerate}
\item The restricted degree valuation has ramification index two.
\item Every nonconstant element of $\C[F,G]$ has even total degree.
\item The closure of $V$ contains $\Delta_L$.
\item The Laurent sum $\mathcal I$ in \eqref{eq:sumweights} is even.
\end{enumerate}
When these conditions hold, exactly one component has closure
containing $\Delta_L$. Its germ at a general point of $\Delta_L$
is a smooth graph with the expansion \eqref{eq:expansion}.
In all cases $e_\infty=1+\epsilon$.
\end{theorem}

\begin{proof}
The first two conditions are equivalent by Proposition~\ref{prop:dim}.
The last two are equivalent by \eqref{eq:parity}, since an
irreducible curve contained in the finite union of the closures
must lie in one of them. The second condition implies the fourth
by $\mathcal I=\deg H(F,G)>0$ in \eqref{eq:sumweights}.

Assume the third condition and fix a nonconstant $f\in\C[F,G]$.
Choose a general direction where its leading form does not vanish.
On the graph of Proposition~\ref{prop:minus}, the leading vectors
of the two points are opposite. Since $f(p_1)=f(p_2)$, comparison
of leading terms gives $(-1)^{\deg f}=1$. This proves the second
condition. The uniqueness, expansion and bound $\epsilon\leq1$
follow from Proposition~\ref{prop:minus}, giving the asserted index.
\end{proof}

\begin{remark}
For $F=x^D+y$, $G=x$ and $D\geq2$, one can use the line $y=0$.
Then $C(T)=T$, so $h_1=2-D$ and all the other $D-1$ weights
equal one. The sum is one, as it must be for this triangular
automorphism followed by a coordinate exchange. In particular,
replacing negative weights by zero would give an incorrect count.
\end{remark}

The index $e_\infty$ concerns the extension $\C(x,y)/\C(F,G)$. The indices
$e_{ij}$ in Theorem~\ref{main:genus} belong to the
extension $\C(W)/p_i^*\C(x,y)$. The choice of compactification
also matters, as the next section shows.

\section{Polynomial shears and affine singularities}\label{sec:shear}

Fix a direction as in Proposition~\ref{prop:minus}. Denote the
target coordinates of \eqref{eq:pi} by $(u,v)$. We first locate
the possible limits of unbounded pairs with bounded $(u,v)$.

\subsection{Properness and the non-proper value line}
If $(x_1,y_1)$ escapes while $u$ remains bounded, then
$|y_1|\to\infty$ along an escaping subsequence, and
$x_1=-P(y_1)+O(1)$. Hence its direction tends to $A$ and its
$F$-value diverges. For bounded $v$ the second entry must then
escape in the same direction. The converse implication holds by
symmetry. In particular $\eps_W=0$ implies that $\pi_{P,Q}$ is
proper, hence finite.

When $\eps_W=1$, set $Y=y_1$ and $x_1=u-P(Y)$ with $u$ bounded.
On the graph at $(A,A)$,
\[
 r=O(|Y|^{-m}),\qquad w=O(|Y|^{1-m}) .
\]
Equation \eqref{eq:expansion} now gives, uniformly for bounded $u$,
\begin{equation}\label{eq:path}
 x_2=P(Y)-u+\alpha+O(|Y|^{1-m}),\qquad
 y_2=\beta-Y+O(|Y|^{-m}).
\end{equation}
Here $2-2m\leq-m$ is essential. Taylor expansion of $Q$ yields
\begin{equation}\label{eq:R}
 u+v=\alpha+R(Y)+O(|Y|^{1-m})+O(|Y|^{n-1-m}),
 \qquad R(Y)=P(Y)+Q(\beta-Y).
\end{equation}
If $n>m$, the polynomial $R$ has degree $n$ and both errors
are of smaller order. If $n\leq m$, both errors tend to zero.
Thus no finite limit is possible when $R$ is nonconstant.
If $R$ is constant, necessarily $n=m$, and every limit lies on
the stated line. Conversely, for any fixed $u$ and all sufficiently
large $Y$ the first entry $(u-P(Y),Y)$ has a second entry on the
analytic graph. Along these pairs $v\to\alpha+R-u$. This
establishes the complete assertion about non-proper values.

\subsection{Boundary intersection multiplicities}
For $u,v$ general let $\Gamma_{P,u}$ and $\Gamma_{Q,v}$ be the
projective closures of the corresponding coordinate curves. The
intersection of their pullbacks on $\Wbar$ has total degree
$mnb_W$ by the intersection product of Cartier divisors
\cite[Ch.~2]{Fulton}. To see that this product counts isolated
points, note that a general affine fiber is finite or empty by
the dimension theorem, and that the only possible boundary
intersection is $(A,A)$. In fact each projective coordinate curve
has just the one point $A$ at infinity, and a pair with one entry
at $A$ and the other finite cannot lie on $\Wbar$, by the
homogenized equality of the $F$-values. All intersections lie in
the smooth locus by Proposition~\ref{prop:minus}.

If $\eps_W=1$, projection identifies the graph germ with the
first plane germ. The first divisor is reduced and has a single
branch there. Indeed, the projective closure of
$Y\mapsto(u-P(Y),Y)$ has normalization $\PP^1$ with just $Y=\infty$
over $A$. For every $u$ its local parametrization is
\[
 z=1/Y,\qquad
 r=\frac{1}{u-P(1/z)},\qquad w=\frac{r}{z}.
\]
Here $\ord_z r=m$ and $\ord_z w=m-1$, with $z=r/w$ off the
boundary. For a reduced plane branch the intersection
multiplicity with a Cartier divisor meeting it properly is the order
of its equation on this normalization \cite[Ch.~1]{Fulton}. In the second plane the local equation
of the other divisor in the chart at $A$ is
\begin{equation}\label{eq:hom}
 x_2^{-n}\bigl(x_2+Q(y_2)-v\bigr)=0 ,
\end{equation}
where the expression is read in the regular variables
$1/x_2,y_2/x_2$. Along the first branch $x_2$ has pole order $m$.
By \eqref{eq:R}, the parenthesis in \eqref{eq:hom} has pole order
$\deg_+R$ if $R$ is nonconstant. For constant $R$ it tends to the
nonzero value $\alpha+R-u-v$ for a general pair $(u,v)$.
The local intersection multiplicity, computed on the normalization
of the first branch, is therefore
\begin{equation}\label{eq:loss}
 mn-\deg_+R .
\end{equation}
Subtracting \eqref{eq:loss} gives \eqref{eq:degree}. For
$\eps_W=0$ there is no subtraction. In both cases the residual
degree is positive by Proposition~\ref{prop:mixed}, which also
establishes dominance in the nonfinite case. Together with
Proposition~\ref{prop:minus} and Theorem~\ref{prop:valuation},
this proves the degree and properness assertions of
Theorem~\ref{main:degree}.

\subsection{Uniform growth and change of compactification}
The properness argument has a quantitative version. When $m=n$
let $a,c$ denote the leading coefficients of $P,Q$, respectively.

\begin{proposition}\label{prop:power}
Suppose $m=n$ and either $\eps_W=0$ or $a+(-1)^m c\ne0$.
There is a constant $C$ such that on $W$
\begin{equation}\label{eq:power}
 |y_1|^m+|y_2|^m\leq C(1+|u|+|v|).
\end{equation}
In particular, \eqref{eq:evenintro} and \eqref{eq:powerintro}
hold simultaneously on all components for a common shear of even
degree.
\end{proposition}

\begin{proof}
Otherwise take a sequence with $H=\max_i|y_i|\to\infty$ and
$|u|+|v|=o(H^m)$. After passing to a subsequence,
$y_i/H\to\eta_i$, with $\max|\eta_i|=1$. Then
\[
 x_1/H^m\longrightarrow-a\eta_1^m,\qquad
 x_2/H^m\longrightarrow-c\eta_2^m.
\]
Dividing the equality of the $F$-values by $H^{mD}$ shows that
the two limits have the same $D$th power, since $F_D(1,0)\ne0$.
Both are therefore nonzero. The limiting directions are $(A,A)$,
forcing $\eps_W=1$. Equation \eqref{eq:expansion} gives
$\eta_2=-\eta_1$ and $a\eta_1^m+c\eta_2^m=0$, a contradiction.
\end{proof}

Combining \eqref{eq:evenintro}, \eqref{eq:sumweights} and
\eqref{eq:parity} determines the full degree after any common
even shear using the Laurent expansion on a single line. With
$\epsilon=\sum_W\eps_W$, it is
\[
 \sum_W\deg(\pi_{P,P}|_W)=m^2(\mathcal I-1)-(m^2-m)\epsilon .
\]
In particular a common quadratic shear has degree
$4(\mathcal I-1)-2\epsilon$. Its residue modulo four detects the
exceptional branch.

This completes the proof of Theorem~\ref{main:degree}. Applying
Proposition~\ref{prop:trace} and Remark~\ref{rem:char} to the
coordinate pairs $(u,y_1)$ and $(v,y_2)$ with $\alpha=1/m$ gives
the following bounds.

\begin{corollary}[Traces and integral equations]\label{cor:trace}
Under the hypotheses of Proposition~\ref{prop:power}, let
$\mathcal B=\OO(W)$, a finite locally free $\C[u,v]$-algebra of
rank $d$. If $H\in\C[Y_1,Y_2]$ has degree $k$, then
\[
 \deg\Tr_{\mathcal B/\C[u,v]} H(y_1,y_2)
       \leq \left\lfloor k/m\right\rfloor .
\]
For a linear form $l$ in $y_1,y_2$, write the characteristic
polynomial of multiplication by $l$ as
$T^d+\sum_{j=1}^d c_j(u,v)T^{d-j}$. Then
$\deg c_j\leq\lfloor j/m\rfloor$.
In particular all mixed moments of total degree less than $m$
are constant.
\end{corollary}

\begin{theorem}[Transformation of the degree valuation under polynomial shears]\label{thm:change}
Let $X=x+P(y)$ and $Y=y$, with $m=\deg P\geq2$ and with the
direction as in Theorem~\ref{main:degree}. Denote the invariants
in these coordinates by primes. For every component $W$,
\begin{equation}\label{eq:change}
 \eps'_W=1\ \Longleftrightarrow\
 \pi_{P,P}|_W\text{ is nonfinite},\qquad
 b'_W=\deg(\pi_{P,P}|_W)+\eps'_W .
\end{equation}
Thus $e'_\infty=2$ precisely when $\pi_{P,P}$ is nonfinite on
some component. In particular, for even $m$ one has
\[
 b'_W=m^2(b_W-\eps_W)+m\eps_W,\qquad
 \epsilon'=0,\qquad e'_\infty=1 .
\]
\end{theorem}

\begin{proof}
Two independent general lines in the new coordinates have equations
$X+aY=u$ and $X+bY=v$. In the old coordinates their defining
polynomials are $P(T)+aT$ and $P(T)+bT$. For $\eps_W=0$ this gives
$b'_W=m^2b_W$. If $\eps_W=1$, write $R=P(T)+P(\beta-T)$.
The correcting polynomial for the two lines is
\[
                 R(T)+(a-b)T+b\beta .
\]
A nonconstant $R$ has even degree by symmetry about $\beta/2$.
The displayed polynomial therefore has degree $\deg R$ for
nonconstant $R$ and degree one for constant $R$. Thus $b'_W$
exceeds $\deg(\pi_{P,P}|_W)$ by one exactly on a component where
the projection is nonfinite, and equals it elsewhere.

We identify the component carrying the new branch directly.
If $\eps'_W=1$, approach the pair of directions
$([\lambda:1:0],[\lambda:1:0])$ by affine pairs on $W$.
Then $|Y_i|\to\infty$ and $X_i/Y_i\to\lambda$. In the old planes
both directions tend to $A$, since $x_i=X_i-P(Y_i)$. By the
choice of $A$ we have $\eps_W=1$, and the pairs lie on the
graph of Proposition~\ref{prop:minus} near $(A,A)$.

On this graph the estimates leading to \eqref{eq:path} hold
uniformly for $|X_1|\leq C|Y_1|$, for any fixed $C$. Indeed,
$r=O(|Y_1|^{-m})$ and $w=O(|Y_1|^{1-m})$ still hold. Hence
\[
 Y_2=\beta-Y_1+O(|Y_1|^{-m}),\qquad
 X_1+X_2=\alpha+R(Y_1)+O(|Y_1|^{-1}),
\]
where the error in $Y_2$ is multiplied by $O(|Y_1|^{m-1})$
when evaluating $P$. Thus $R(Y_1)=O(|Y_1|)$ along the sequence.
Symmetry forces $R$ to be constant.

Conversely, suppose $\eps_W=1$ and $R$ is constant. Set
$X_1=\lambda Y_1$ on the graph for all sufficiently large $|Y_1|$.
The same estimates give $X_2/Y_2\to\lambda$. Varying $\lambda$
shows that the new closure contains the diagonal at infinity.
Theorem~\ref{main:degree} now gives \eqref{eq:change}, and
\eqref{eq:valuation} in the new coordinates gives
\eqref{eq:transformintro}. For even $m$ the leading terms of $R$ add.
\end{proof}

\begin{remark}\label{rem:cubic}
Suppose $\eps_W=1$ and write $Z=T-\beta/2$. For a common cubic
$P(T)=Z^3+aZ^2+cZ+e$, the correcting polynomial is
$R(T)=2aZ^2+2e$. The degree is $9(b_W-1)+2$ for $a\ne0$ and
$9(b_W-1)$ for $a=0$. In the latter case the non-proper value
line is $u+v=\alpha+2e$. Both shear polynomials are monic
throughout this family, yet changing the quadratic coefficient
can change both the degree and properness.
\end{remark}

\subsection{Singularities of general line images}
Let $D'$ be a reduced plane curve. At an affine point $a$ we put
$\delta_a(D')=\dim_\C(\widetilde{\OO}_{D',a}/\OO_{D',a})$,
where the tilde denotes integral closure. This counts intersections
of branches with their local multiplicities when all branches are
smooth.

\begin{proposition}\label{prop:delta}
Equations \eqref{eq:deltaintro} and \eqref{eq:deltam} hold.
All affine singularities of the image of a general line are
ordinary multiple points, with an ordinary $r$-fold point
contributing $\binom r2$ to $\delta_1$.
\end{proposition}

\begin{proof}
Let $\Gamma$ be a polynomial coordinate line in the source and
write $D'=\sigma(\Gamma)$. The map $\Gamma\to D'$ is finite and
birational by the argument of Proposition~\ref{prop:mixed}. It is
the normalization and its differential never vanishes.
Consequently all analytic branches at an affine point $a$ are
smooth and are indexed by the points above $a$. If $b,b'$ are
distinct points above $a$, write $f_b,f_{b'}$ for local
parametrizations of the corresponding image branches. Their
intersection multiplicity is the length of the local algebra
\[
 \C\{z,w\}/\bigl(f_b^{(1)}(z)-f_{b'}^{(1)}(w),
                   f_b^{(2)}(z)-f_{b'}^{(2)}(w)\bigr).
\]
This is exactly the local algebra of $V\cap(\Gamma\times\Gamma)$
at $(b,b')$. The $\delta$-invariant of a union of smooth branches
is the sum of their pairwise intersection multiplicities. Indeed,
for two reduced germs with coprime equations $f,g$ in the local
analytic ring $A$ of the plane, the exact sequence
\[
 0\longrightarrow A/(fg)\longrightarrow A/(f)\oplus A/(g)
   \longrightarrow A/(f,g)\longrightarrow0
\]
gives the formula by comparison with normalization and induction
on the number of branches. Counting both orders of each pair gives
\begin{equation}\label{eq:lengthdelta}
 2\delta_{\fin}(D')=\operatorname{length}
             \bigl(V\cap(\Gamma\times\Gamma)\bigr).
\end{equation}

For a general line $\ell$ take coordinates in which $\ell$ is
$y=c$ with point at infinity $A$ as in Proposition~\ref{prop:minus}.
The two line conditions have intersection number $b_W$. A boundary
intersection is possible only at $(A,A)$ and only if $\eps_W=1$.
On that graph the first line is $w=cr$. Along it the equation
of the second line is
\[
 \frac{y_2-c}{x_2}=\frac{\beta-2c+O(r)}{x_2}.
\]
Since $1/x_2$ has a simple zero, this costs exactly one point of
intersection for $2c\ne\beta$. The affine length is therefore
$b_W-\eps_W$. Sum over $W$ and use \eqref{eq:sumweights} and
Proposition~\ref{prop:mixed} to obtain \eqref{eq:deltaintro}.

The morphism from $W$ to the space of affine lines sending a pair
to its joining line has precisely these intersections as its
scheme-theoretic fibers. Indeed, locally one solves the two
linear incidence equations for the line parameters using a
nonzero difference of coordinates of the two points. Since
$b_W-\eps_W>0$, this morphism is dominant and generically finite.
In characteristic zero a general fiber is reduced. Thus every
pair of distinct branches above an affine multiple point meets
transversely for a general line.

Finally for $\Gamma=\{x+P(y)=c\}$ with $m$ even, the right hand
side of \eqref{eq:lengthdelta} is the length of the fiber of
$\pi_{P,P}$ over $(c,c)$. Finite flatness makes that length
independent of $c$, and \eqref{eq:evenintro} gives
\[
 2\delta_{\fin}(D')=m^2\sum_W(b_W-\eps_W)+m\epsilon
                    =2m^2\delta_1+m\epsilon .
\]
This is \eqref{eq:deltam}. No transversality assertion for the
special members of this pencil is needed.
\end{proof}

\subsection{The exceptional member of an odd shear pencil}
For a polynomial $P$ of degree $m\geq2$ in the chosen general
direction, set
\[
 \delta_P(c)=\delta_{\fin}\bigl(\sigma(\{x+P(y)=c\})\bigr).
\]
If $\epsilon=0$, finite flatness gives $\delta_P(c)=m^2\delta_1$
for every $c$. If $\epsilon=1$, put $R(T)=P(T)+P(\beta-T)$.
For nonconstant $R$, the same argument gives
\begin{equation}\label{eq:deltaall}
 2\delta_P(c)=2m^2\delta_1+\deg R\qquad(c\in\C).
\end{equation}
Indeed, $\deg R$ is even by symmetry about $\beta/2$.
The remaining case has a distinguished member.

\begin{proposition}\label{prop:odd}
Suppose $\epsilon=1$ and $R$ is constant. Then $m$ is odd,
$m\geq3$. Put $c_*=(\alpha+R)/2$. On the graph of
Proposition~\ref{prop:minus} take $y_1=1/z$,
$x_1=c_*-P(1/z)$ and write
\[
 \Delta(z)=x_2+P(y_2)-c_* .
\]
Then $\Delta$ has finite even order $\ell\geq m-1$ at zero, and
\[
 \delta_P(c)=
 \begin{cases}
 m^2\delta_1 & c\ne c_*,\\
 m^2\delta_1-\ell/2 & c=c_* .
 \end{cases}
\]
Write $x_1+x_2=A(w)+rA_1(r,w)$ as in the proof of
Proposition~\ref{prop:minus}. Then $\ell=m-1$ if and only if
$A'(0)\ne0$. Otherwise $\ell\geq m+1$.
\end{proposition}

\begin{proof}
Cancellation of the leading terms of $R$ forces $m$ odd.
For $c\ne c_*$ the boundary contribution is $m^2$ by
\eqref{eq:hom}, since the factor in parentheses tends to
$\alpha+R-2c\ne0$. The affine intersection is finite even for
$c=c_*$, because a coordinate line maps finitely and birationally
onto its image and has only finitely many pairs of distinct points
over the same value. If $\Delta$ vanished identically, every
small nonzero $z$ would give such a pair on the same coordinate
line, with distinct first entries as $z$ varies.

We sharpen the second estimate in \eqref{eq:path}. In the notation
of the proof of Proposition~\ref{prop:minus}, restrict the graph
to $y_1=0$. Along this germ
\[
 x_2=-r^{-1}+\alpha+O(r),\qquad
 y_2=\beta+r B_1(0,0)+O(r^2).
\]
The residue of $y_2\,\dd x_2$ is $B_1(0,0)$. By \eqref{eq:exact} it
vanishes, since the primitive is the restriction of a polynomial in the four
affine coordinates, all meromorphic on this germ. Thus
$rB_1(r,w)=O(rw)+O(r^2)$. Also $B'(w)=wA'(w)$, whence
$B(w)=\beta+A'(0)w^2/2+O(w^3)$. If $a$ denotes the leading
coefficient of $P$, then $r=-z^m/a+O(z^{m+1})$ and $w=r/z$ on
the distinguished member. Therefore
\begin{align*}
 x_1+x_2-\alpha&=-A'(0)z^{m-1}/a+O(z^m),\\
 y_1+y_2-\beta&=A'(0)z^{2m-2}/(2a^2)+O(z^{2m-1}).
\end{align*}
Since $m$ is odd, $P'(\beta-1/z)=ma z^{1-m}+O(z^{2-m})$.
The terms of order at least two in the Taylor expansion of
$P(y_2)$ about $\beta-1/z$ are $O(z^{3m-2})$. Using
$2c_*=\alpha+R$ gives
\[
 \Delta(z)=\frac{m-2}{2a}A'(0)z^{m-1}+O(z^m).
\]
Pulling \eqref{eq:hom} back to the normalized first branch gives
$\ord_z(x_2^{-m}\Delta)=m^2+\ell$. No other component meets both
divisors at infinity. Hence
\eqref{eq:lengthdelta} and \eqref{eq:deltaintro} give
\[
 2\delta_P(c_*)=m^2\sum_W b_W-m^2-\ell=2m^2\delta_1-\ell .
\]
In particular $\ell$ is even, which together with the expansion
proves the criterion for equality.
\end{proof}

\subsection{A discriminant interpretation}
The discriminant explains both the cutoff $2-D$ and the exceptional
term in \eqref{eq:deltam}. For a finite birational parametrization
$(f(y),g(y))$ of a plane curve $D'$, set $d=\deg f>0$,
$S=f^{1/d}$ near infinity and $g=L(S)$. With $\deg_S$ denoting the
highest Laurent exponent, possibly negative, one has
\begin{equation}\label{eq:disc}
 2\delta_{\fin}(D')+d-1
 =\sum_{\substack{\eta^d=1\\ \eta\ne1}}
       \deg_S\bigl(L(S)-L(\eta S)\bigr).
\end{equation}
Indeed the determinant of the inclusion
$\C[f,g]\subset\C[y]$ in the respective power bases in $g$ and $y$
over $\C[f]$ has degree $\dim_\C(\C[y]/\C[f,g])=\delta_{\fin}(D')$
in $f$. The second discriminant has degree $d-1$ by the resultant
with $f'$, and the first acquires twice the degree of the determinant.
In its product of ordered differences each ratio $\eta\ne1$
occurs $d$ times, giving \eqref{eq:disc} since $S^d=f$.

On $y=c$, \eqref{eq:local} gives $G=C(T)+(J/D)cT^{1-D}+O(T^{-D})$.
For $\zeta\ne1$ the exponent of the difference is $h_\zeta$
unless it cancels through $2-D$. By Lemma~\ref{lem:local} and
Proposition~\ref{prop:minus} this happens only for $\epsilon=1$,
$\zeta=-1$. The next coefficient varies linearly with $c$ with
nonzero slope, so the exponent is then $1-D$ for general $c$.
Omitting $h_1=2-D$ gives $2\delta_1+D-1=\mathcal I-(2-D)-\epsilon$.

On $x+P(y)=c$ with $m$ even, take $d=mD$ and $S^m=T$.
Then $y=aS+O(1)$ with $a\ne0$. With $p=1+m(1-D)$,
\[
 L(S)=C(S^m)+\frac{Ja}{D}S^p+O(S^{p-1}).
\]
In \eqref{eq:disc} group the roots by $\zeta=\eta^m$.
Each ordinary group contributes $m^2h_\zeta$, since
$mh_\zeta\geq m(2-D)>p$. In the group $\zeta=1$ and, when
$\epsilon=1$, the group $\zeta=-1$, the remaining terms from
$C(S^m)$ have exponent at most $m(1-D)<p$. In the first group
$\eta^p=\eta$ and in the second $\eta^p=-\eta\ne1$ since $m$ is
even. Their contributions are $(m-1)p$ and $m\epsilon p$. Thus
\begin{align*}
 2\delta_P(c)
 &=m^2\bigl(\mathcal I-(1+\epsilon)(2-D)\bigr)
       +(m-1+m\epsilon)p-(mD-1)\\
 &=m^2(\mathcal I-1)-(m^2-m)\epsilon
   =2m^2\delta_1+m\epsilon .
\end{align*}
The leading coefficient $Ja/D$ is nonzero for every $c$.

\section{Ramification, genera and missing divisors}\label{sec:genus}

We prove Theorem~\ref{main:genus} and compute the sums of its
invariants using the normalization of the target of $\sigma$.
Fix a component $W$ and an index $i$.

\subsection{The finite model}
The morphism $p_i\colon W\to\A^2$ is quasi-finite, separated and
dominant. Its factorization through $Z_i^\fin$ is an open immersion
by Zariski's Main Theorem and normality. Write $\mathcal D_i$ for
the reduced union of the curves in $Z_i^\fin\setminus W$ and put
\begin{equation}\label{eq:cycles}
 \mathcal M_i=(\nu_i)_*\mathcal D_i,\qquad
 \mathcal B_i=(\nu_i)_*
  \left(\sum_{E\subset Z_i^\fin}(e_E-1)E\right),
\end{equation}
where $E$ runs over prime divisors and $e_E$ is the ramification
index at its generic point. Pushforward multiplies each coefficient
by the degree of $E$ over its image. Every term with $e_E>1$ is
supported on $\mathcal D_i$, since $p_i$ is \et{}. The degrees
of these two cycles are $M_i$ and $B_i$ in \eqref{eq:brdef}.

There is at least one missing curve. Otherwise the complement of
$W$ in $Z_i^\fin$ has codimension at least two. Since $Z_i^\fin$
is normal and affine, restriction identifies its coordinate ring
with $\OO(W)$. Both varieties are affine, so the open immersion is
an isomorphism, contrary to Lemma~\ref{lem:notfinite}. In particular
\begin{equation}\label{eq:Mpos}
 M_i\geq1 .
\end{equation}

We specify the choice of $A$ in Theorem~\ref{main:genus}.
Exclude the points at infinity of the supports in \eqref{eq:cycles}
and the finitely many points on $L$ above which $Z_i$ or the
reduced inverse image of $L$ is singular, or the latter fails to
be \et{} over $L$. Normality in codimension one and separability
of maps of curves justify these exclusions. At each point above a
remaining $A$ there are local analytic coordinates in which
$\nu_i$ has the form
\begin{equation}\label{eq:tame}
 (a,b)\longmapsto(a^e,b),\qquad L=\{\text{first coordinate}=0\}.
\end{equation}
Indeed a local equation of $L$ pulls back to a unit times the
$e$th power of a transverse parameter. Absorb the unit by taking
an analytic $e$th root and use the pullback of a coordinate along
$L$ as the second parameter. Take the union of these finite
exceptional sets for both projections of all components and
those of Proposition~\ref{prop:minus}.
These choices require smoothness only at the points used in the
local models. No global smoothness of $Z_i$ is needed. Once the
direction is fixed, the finitely many excluded parameter values
in a particular pencil may depend on its defining polynomial.

\subsection{Finite points of the section}
Let $\Gamma$ be $x+P(y)=t$ for a fixed polynomial $P$ of degree
$m\geq2$ and general $t$, or a general line of direction $A$ for
$m=1$. The section $C=p_i^{-1}(\Gamma)$ is smooth and geometrically
integral. For $m\geq2$ choose a shear of a different degree at least
two on the other factor. Theorem~\ref{main:degree} gives a finite
map, since the sum in \eqref{eq:degree} is then nonconstant.
Lemma~\ref{lem:connected} applies because the differential of
$x_i+P(y_i)$ never vanishes. For $m=1$ use an independent second
direction as in Proposition~\ref{prop:mixed}, excluding also any
$A$ for which the entire ruling $\{A\}\times L$ or $L\times\{A\}$
lies in $\Wbar$. There are only finitely many such directions.

The projection to $\Gamma$ extends on the smooth completion to a
map of degree $q$
\[
 f\colon\Cbar\longrightarrow\overline\Gamma^{\,\nu}\simeq\PP^1 ,
\]
where the target is the normalization of the projective plane
curve. Over a dense open of $\Gamma$ the inverse image in $Z_i$
is that in $W$. No additional curve over $\Gamma$ can lie in the
boundary since $\nu_i$ is finite and $\Gamma$ is general in its
pencil. Thus we may count points and ramification on the
normalization of the pullback.

Each irreducible curve $D'$ in the support of $\mathcal M_i$ meets
$\Gamma$ in $m\deg D'$ distinct finite points for general $t$.
In fact there is no intersection at infinity, and the function
defining the pencil on the normalization of $D'$ is nonconstant
and separable. We may avoid the images of the finitely many
singular points, crossings and exceptional points on the missing
curves. This also avoids any isolated missing points. Above each
intersection the transverse pullback of the local model
\eqref{eq:tame}, now along $D'$, has one smooth branch for each
point over the intersection, with index $e_E$ on $E$. Thus
\begin{align}
 \#\{\text{punctures above finite points of }\Gamma\}&=mM_i,
       \label{eq:finitepunct}\\
 \sum_{P\in f^{-1}(\Gamma)}(e_P(f)-1)&=mB_i .
       \label{eq:finitebranch}
\end{align}
A missing point with index one contributes to the first count
and contributes zero to the second.

\subsection{The point above infinity}
For $m\geq2$ the parameter $z=1/y$ on $\Gamma$ gives
\[
 \frac1x=\frac{1}{t-P(1/z)}=z^m\gamma(z),\qquad
 \gamma(0)\ne0 .
\]
The contact order with $L$ is $m$. For a line this order is one.
At a point above $A$ with index $e$, the normalized pullback in
\eqref{eq:tame} is obtained by normalizing $a^e=z^m$ after
absorbing a unit. With $d'=\gcd(e,m)$ this equation factors into
$d'$ branches of the form
\[
 a^{e/d'}=\zeta z^{m/d'},\qquad \zeta^{d'}=1 .
\]
Each has index $e/d'$ over the $z$-disk. The total number of
points over infinity is $c_i(m)$ and their ramification contribution
is $q-c_i(m)$. All of these points are missing from $C$.

Combining this with \eqref{eq:finitepunct} gives the formula for
$r_i(m)$. Riemann--Hurwitz and \eqref{eq:finitebranch} yield
\[
 2g_i(m)-2=-2q+mB_i+q-c_i(m).
\]
Taking $m=1$ gives
\begin{equation}\label{eq:lineB}
 B_i=q+h_i-2+2g_i(1)\geq q-1 .
\end{equation}

\subsection{Genus decomposition and the Euler characteristic}
Substituting \eqref{eq:lineB} into \eqref{eq:genusform} gives
\begin{equation}\label{eq:decomp}
 2g_i(m)=2mg_i(1)+(m-1)(q-2)
          +\sum_{j=1}^{h_i}\bigl(m-\gcd(m,e_{ij})\bigr).
\end{equation}
For every $m\geq1$ we have
\begin{align}
 2g_i(m)&\geq(m-2)(q-1),\qquad r_i(m)\geq m+1,
                       \label{eq:lowergenus}\\
 2g_i(m)&\geq(m-1)(q-2)+2mg_i(1). \label{eq:lowergenus2}
\end{align}
The sum in \eqref{eq:decomp} is nonnegative, so equality in
\eqref{eq:lowergenus2} holds precisely when $m\mid e_{ij}$ for all
$j$. For the first bound in \eqref{eq:lowergenus}, rewrite
\eqref{eq:decomp} as
\[
 2g_i(m)-(m-2)(q-1)
     =m\bigl(h_i-1+2g_i(1)\bigr)+q-c_i(m).
\]
Both terms are nonnegative. Equality holds precisely when
$g_i(1)=0$, $h_i=1$ and $q\mid m$, since then the only index at
infinity is $q$. The puncture bound in \eqref{eq:lowergenus}
follows from \eqref{eq:Mpos} and $c_i(m)\geq1$. The mixed degree
estimate \eqref{eq:missingintro} will follow below.

\begin{corollary}[Minimal puncture count]\label{cor:minimal}
For $m\geq1$ one has $r_i(m)=m+1$ if and only if
$M_i=1$, $h_i=1$ and $\gcd(m,q)=1$. In this case $g_i(1)=0$,
$B_i=q-1$ and $2g_i(m)=(m-1)(q-1)$. If the minimum occurs for
both projections, even for different values of $m$, then $q=1$.
\end{corollary}

\begin{proof}
By \eqref{eq:genusform} the minimum is equivalent to $M_i=c_i(m)=1$.
The sum defining $c_i(m)$ must then consist of one term, with
$e_{i1}=q$. In particular a general line section has exactly two
punctures. Its degree-$q$ map to the completed line can ramify
only at these two points. Riemann--Hurwitz forces genus zero and
total ramification at both. The formulas follow from
\eqref{eq:lineB} and \eqref{eq:genusform}. If this occurs on both
sides, take independent directions as in Proposition~\ref{prop:mixed}
and apply Corollary~\ref{thm:two}.
\end{proof}

\begin{corollary}[Linearity of the Euler characteristic]\label{cor:euler}
For a general open section $C_m$ of the $i$th pencil, including
the line case $m=1$, one has
\[
 \chi_c(C_m)=q-m(B_i+M_i)=m\chi_c(C_1)-(m-1)q .
\]
\end{corollary}

\begin{proof}
Substitute \eqref{eq:genusform} into
$\chi_c(C_m)=2-2g_i(m)-r_i(m)$. The terms $c_i(m)$ cancel.
Evaluating at $m=1$ gives the second expression.
\end{proof}

\begin{corollary}\label{cor:genus2}
For a quadratic shear in a general direction, a rational general
section with $q>1$ is possible only for $q=2$. In that case it is
rational exactly when $B_i=1$. For every even $m\geq4$, a common
shear of degree $m$ gives finite projection, sublinear growth and
general sections of genus at least $q-1$ on every component.
\end{corollary}

\begin{proof}
For $m=2$, \eqref{eq:lowergenus2} excludes rational sections
when $q>2$.
For $q=2$ both partitions of $2$
give $c_i(2)=2$, so $g_i(2)=B_i-1$. The last statement follows
from \eqref{eq:powerintro} and \eqref{eq:lowergenus}.
\end{proof}

\subsection{Mixed degree and the missing divisor}
We now distinguish the missing prime divisors with index one.
In the notation of \eqref{eq:cycles} put
\[
 \mathcal U_i=(\nu_i)_*\!
        \sum_{\substack{E\subset\mathcal D_i\\e_E=1}}E,
 \qquad U_i=\deg\mathcal U_i .
\]
We restore the subscript $W$ on these cycles and their degrees
when summing over components.

\begin{proposition}[Pole orders and missing divisors]\label{prop:missing}
For $i=1,2$ one has
\begin{equation}\label{eq:missing}
 b_W\geq q_W+M_{i,W}+U_{i,W}.
\end{equation}
In particular
\[
 b_W\geq q_W+\max\{2,M_{1,W}+U_{1,W},M_{2,W}+U_{2,W}\}.
\]
\end{proposition}

\begin{proof}
Choose independent general directions and determinant-one
coordinates $(t,u),(s,v)$ as in Proposition~\ref{prop:mixed}.
Consider the geometric generic $t$-section. On its completion
write $a_P=-\ord_P s$ and $n_P=\max(0,-\ord_P u)$ at each puncture.
The proof of Proposition~\ref{prop:mixed} gives
\[
 a_P\geq\max\{1,n_P\},\qquad -\ord_P v\leq a_P,\qquad
 \sum_P n_P=q,\qquad \sum_P a_P=b_W .
\]
These pole orders agree with those on a general complex section
by the specialization argument preceding Lemma~\ref{lem:simplepole}.

By \eqref{eq:finitepunct} there are $M_1$ punctures with $n_P=0$.
Exactly $U_1$ of these are unramified for the map given by $u$,
by the transverse local model \eqref{eq:tame}. At each such point
$a_P=1$ would force $\dd u$ to vanish by Lemma~\ref{lem:simplepole},
so $a_P\geq2$. Separating the finite values from the poles gives
\[
 b_W=\sum_{n_P>0}a_P+\sum_{n_P=0}a_P
       \geq q+(M_1-U_1)+2U_1=q+M_1+U_1 .
\]
Interchanging the two projections proves the other inequality.
Now apply $b_W\geq q_W+2$ from Proposition~\ref{prop:mixed}.
\end{proof}

This proves \eqref{eq:missingintro} and completes the proof of
Theorem~\ref{main:genus}. For the finite projection obtained from
a common even shear we also have a direct comparison.

\begin{corollary}[Even shear sections]\label{cor:shearbound}
Let $m\geq2$ be even. For either projection, in a general direction,
\begin{equation}\label{eq:shearbound}
 m^2(b_W-\eps_W)+m\eps_W
      \geq q_W+mM_{i,W}+c_{i,W}(m).
\end{equation}
In particular $4b_W-2\eps_W\geq q_W+2M_{i,W}+c_{i,W}(2)$.
\end{corollary}

\begin{proof}
By \eqref{eq:evenintro} and \eqref{eq:powerintro}, a common
degree-$m$ shear gives a finite projection of the indicated degree
with sublinear complementary coordinates. Apply \eqref{eq:poles}
to its general $i$th section and use $r_i(m)=mM_i+c_i(m)$.
\end{proof}

\subsection{Affine singularities and non-proper geometry}
Let $Y=\A^2$ be the target of $\sigma$ and $U=\A^2$ its source.
Write $\rho\colon Z\to Y$ for the normalization in $\C(U)$.
Again $U$ is an open subset of $Z$. Define cycles on $Y$ by
\[
 \mathcal B_\sigma=\rho_*\Ram_\rho,\qquad
 \mathcal M_\sigma=\rho_*[(Z\setminus U)_{\mathrm{red}}]_1 .
\]
The support of the second cycle is the divisorial part of the
non-proper value set. The finite model records multiplicities that
are lost when only this support is retained.

Define an effective cycle on the original target by
\[
 \mathcal U_\sigma=
 \sum_{\substack{E\subset Z\setminus U\\ e_E=1}}
 [\C(E):\C(\rho E)]\,[\rho E],
\]
where the sum runs over missing prime divisors of the finite model.

\begin{proposition}\label{prop:aggregate}
For either choice of $i$, as cycles on the source plane,
\begin{equation}\label{eq:aggregate}
 \sum_W\mathcal B_{i,W}=\sigma^*\mathcal B_\sigma,\qquad
 \sum_W\mathcal M_{i,W}=\sigma^*\mathcal M_\sigma .
\end{equation}
The index-one part satisfies
$\sum_W\mathcal U_{i,W}=\sigma^*\mathcal U_\sigma$.
In particular, if $C_i(m)=\sum_W c_{i,W}(m)$, then
\begin{align*}
 2\sum_W g_{i,W}(m)-2\kappa
 &=m\deg(\sigma^*\mathcal B_\sigma)-(N-1)-C_i(m),\\
 \sum_W r_{i,W}(m)
 &=m\deg(\sigma^*\mathcal M_\sigma)+C_i(m).
\end{align*}
\end{proposition}

\begin{proof}
Consider $U\times_Y Z$ as a finite scheme over $U$. Its map to
$Z$ is \et{}, so it is normal. The open subset $U\times_Y U$ is
dense since the projection to $Z$ is open and $U$ is dense in
$Z$. The diagonal section is closed by separatedness and open
because the finite projection is \et{} along it. It is thus a
component isomorphic to $U$ and contributes to none of the cycles.
Each remaining component is finite and normal over $U$, contains
one $W$ as a dense open set and hence equals $Z_{1,W}^\fin$ by
uniqueness of normalization. At codimension one, \et{} pullback
preserves local uniformizers on both base and cover. It therefore
preserves the ramification indices and pulls the reduced boundary
back to the reduced boundary. Proper pushforward of these divisors
commutes with flat pullback \cite[Proposition~1.7]{Fulton}.
The argument also applies to the subcycle of missing divisors
with index one. This proves the three identities for $i=1$.
Exchange proves them for $i=2$. Summing \eqref{eq:genusform}
proves the numerical formulas.
\end{proof}

For example, \eqref{eq:lineB} and \eqref{eq:Mpos} give
\[
 \deg(\sigma^*\mathcal B_\sigma)\geq N-1-\kappa,\qquad
 \deg(\sigma^*\mathcal M_\sigma)\geq \kappa .
\]

\begin{corollary}[Affine singularities and the missing divisor]\label{cor:global}
For the Laurent sum $\mathcal I$ of a general line,
\begin{equation}\label{eq:globalstrong}
 \mathcal I-N\geq
 \max\{2\kappa,\deg(\sigma^*(\mathcal M_\sigma+\mathcal U_\sigma))\}.
\end{equation}
Consequently,
\[
 2\delta_1\geq N-1-\epsilon+
       \deg(\sigma^*(\mathcal M_\sigma+\mathcal U_\sigma)).
\]
\end{corollary}

\begin{proof}
By \eqref{eq:qb} and \eqref{eq:sumweights},
$\mathcal I-N=\sum_W(b_W-q_W)$. Each summand is at least two.
For either fixed $i$, summing \eqref{eq:missing} and applying
Proposition~\ref{prop:aggregate} gives the second bound in the
maximum. Now use $2\delta_1=\mathcal I-1-\epsilon$ from
\eqref{eq:deltaintro} to obtain \eqref{eq:globaldelta}.
\end{proof}

\subsection{Components of degree one}
Write $(\mathcal B_\sigma)_{\rm red}$ for the sum of the prime
components of the branch locus, each with coefficient one.

\begin{corollary}[Degree one and field automorphisms]\label{cor:unitsheets}
For either projection one has inequalities of effective cycles
\begin{equation}\label{eq:cycleineq}
 \sum_{q_W=1}\mathcal M_{i,W}
 \ \leq\ \sigma^*\mathcal U_\sigma
 \ \leq\ \sigma^*
 \bigl(\mathcal M_\sigma-(\mathcal B_\sigma)_{\rm red}\bigr).
\end{equation}
Writing $K=\C(F,G)$ and $L_0=\C(x,y)$, one has
\[
 |\Aut_K L_0|-1=\#\{W\mid q_W=1\}
 \ \leq\
 \deg\!\left(\sigma^*
 \bigl(\mathcal M_\sigma-(\mathcal B_\sigma)_{\rm red}\bigr)\right).
\]
One also has $|\Aut_K L_0|-1\leq\mathcal I-N-\deg(\sigma^*\mathcal M_\sigma)$.
In particular, if $\mathcal M_\sigma=(\mathcal B_\sigma)_{\rm red}$,
every component has degree at least two and
$\Aut_K L_0$ is trivial.

If $q_W=1$ and the complement of $p_1(W)$ is an irreducible
curve, then both complements $\A^2\setminus p_i(W)$ are isomorphic
to $\A^1$ with the same finite number of points removed.

Let $a=|\Aut_K L_0|$ and let $D_{\rm u}$ be the reduced support
of $\sigma^*\mathcal U_\sigma$. Then
\[
 a\mid N,\qquad a\mid 1-\chi_c(D_{\rm u}),\qquad
 a>1\ \Longrightarrow\ \deg D_{\rm u}\geq3 .
\]
If $V\ne\varnothing$, then $3a\leq N$.
If $a>1$ and $D_{\rm u}$ is irreducible, then $a=2$ and
$D_{\rm u}$ is isomorphic to $\A^1$ with a positive even number
$r$ of points removed. In this case $\deg D_{\rm u}\geq r+1$.
\end{corollary}

\begin{proof}
For $q_W=1$ the finite model is the source plane itself, so
every missing divisor on it has index one. The first inequality
follows by retaining just these terms in
$\sigma^*\mathcal U_\sigma=\sum_W\mathcal U_{i,W}$
from Proposition~\ref{prop:aggregate}. Each prime component of the
branch locus has at least one ramified prime divisor over it.
This divisor is missing from $U$ and its residue degree is at
least one. Hence
$\mathcal M_\sigma-\mathcal U_\sigma\geq
(\mathcal B_\sigma)_{\rm red}$, proving the second inequality.

The generic point of a component of degree one gives a rational
self-map $p_2p_1^{-1}$ of the source fixing $\sigma$. On function
fields it gives a $K$-embedding $L_0\to L_0$, necessarily an
automorphism since $L_0/K$ is finite. Conversely, the graph of a
nonidentity $K$-automorphism on a dense open set where the two
points are distinct has closure in $V$. Its dimension is two, so
it is a component, and the first projection has degree one. These
constructions are inverse. Taking degrees in \eqref{eq:cycleineq},
using $M_{i,W}\geq1$ and then \eqref{eq:globalstrong}, proves
the asserted bound and also gives
\[
 |\Aut_K L_0|-1\leq\deg(\sigma^*\mathcal U_\sigma)
            \leq\mathcal I-N-\deg(\sigma^*\mathcal M_\sigma).
\]

Let $K'$ be the fixed field of $\Aut_K L_0$. By Artin's theorem,
$N=a[K':K]$. Suppose $V\ne\varnothing$. If $K'=K$, then all
components have degree one by \eqref{eq:qb}. Their finite models
are planes mapping isomorphically to the base, so
$\sigma^*\mathcal B_\sigma=0$ by \eqref{eq:aggregate}. Hence
$\mathcal B_\sigma=0$, since the pullback of a nonconstant
polynomial is nonconstant and has an affine zero. The finite
normalization $\rho$ is then \et{} over every codimension-one
point of the target. Indeed, over its discrete valuation ring
the finite algebra is torsion free and all indices are one,
with separable residue extensions. Thus $\rho$ is a connected
finite \et{} cover off a finite set. The complement of finitely
many points in $\C^2$ is simply connected, so $N=1$, a
contradiction. If $[K':K]=2$, some nonconstant squarefree
$h\in\C[U,V]$ has $h(F,G)$ a square in $K'\subset L_0$. This
contradicts reducedness of the pullback, as in the last paragraph
of the proof of Theorem~\ref{main:gap}. Hence $[K':K]\geq3$.

Assume $a>1$. For each $W$ of degree one the projections are
open immersions. Their images omit at least one curve by
\eqref{eq:Mpos}, and all omitted curves lie in $D_{\rm u}$ by
\eqref{eq:cycleineq}. There are no isolated omitted points.
Indeed, after deleting the omitted curves we have a normal
principal affine open, and deleting finitely many points from it
does not change its ring of regular functions. Since $W$ is
affine, the two opens must coincide.

Put $U^\circ=\A^2\setminus D_{\rm u}$. Both images contain
$U^\circ$, which is the inverse image under $\sigma$ of the
complement of the support of $\mathcal U_\sigma$. Hence each
$p_2p_1^{-1}$ restricts to an automorphism of $U^\circ$, with
inverse induced by exchange. The resulting group of order $a$
acts freely, since every nonidentity graph lies in $V$. The
covering of the quotient gives $a\mid\chi_c(U^\circ)=1-\chi_c(D_{\rm u})$.
No nonidentity element extends to a plane automorphism. Such an
extension would still preserve $\sigma$ by density and would
generate a free cyclic action on $\A^2$ as in the proof of
Lemma~\ref{lem:notfinite}.

If $\A^2\setminus p_1(W)$ is irreducible for a degree-one $W$,
apply \cite[Theorem~1]{BFH} to the open embedding
$p_2p_1^{-1}\colon p_1(W)\to\A^2$. It cannot extend to a plane
automorphism by the preceding argument. The theorem gives the
assertion about both complements.

Suppose now that $D_{\rm u}$ is irreducible. By \cite[Theorem~1]{BFH}
the existence of a nonextendible automorphism of its complement makes
$D_{\rm u}$ isomorphic to $\A^1$ minus $r$ points. If $r=0$,
the same theorem makes $D_{\rm u}$ equivalent to a line.
Take an irreducible equation $h$ of the component of
$\operatorname{Supp}\mathcal U_\sigma$ dominated by $D_{\rm u}$.
The zero scheme of $h\circ\sigma$ is reduced by \'etaleness and
has support $D_{\rm u}$. Thus for $r=0$ the polynomial $h\circ\sigma$
would be a coordinate in $K$, contradicting \eqref{eq:primitive}
since $a>1$. Now $a\mid r$, so $r\geq2$.
By \cite[Corollary~1.3]{BFH} the subgroup of automorphisms of
$U^\circ$ extending to the plane has index at most two. Its
intersection with our group is trivial, so $a=2$. On the
normalization of the projective closure of $D_{\rm u}$ the
line at infinity cuts out a divisor supported at $r+1$ distinct
points. Its degree is $\deg D_{\rm u}$.

Finally, a reducible $D_{\rm u}$ of degree at most two is the
union of two lines. On either line $\sigma$ is noninjective by
\cite{Gwo}, since $a>1$. Its restriction is finite and birational
onto its image by Lemma~\ref{lem:line}, so two distinct points
with the same image lie over a singular point of that image
curve. The curve is a component of
$\operatorname{Supp}\mathcal U_\sigma$. Its singular point is
singular also on the reduced union. If $H$ defines this union,
then $H\circ\sigma$ defines $D_{\rm u}$ and is reduced by
\'etaleness. The chain rule gives two singular points on
$D_{\rm u}$, whereas two lines have at most one.
\end{proof}

\begin{corollary}[Ramification and the geometric degree]\label{cor:geometric}
Let $a=|\Aut_{\C(F,G)}\C(x,y)|$. Then
\begin{equation}\label{eq:degreecount}
 2\kappa\leq N+a-2,\qquad
 2\deg(\sigma^*\mathcal B_\sigma)\geq N-a .
\end{equation}
In particular,
\begin{align}
 \deg\bigl(\sigma^*(2\mathcal B_\sigma+\mathcal U_\sigma)\bigr)
     &\geq N-1, \label{eq:jointbound}\\
 \mathcal I+2\deg(\sigma^*\mathcal B_\sigma)
     &\geq 2N-1+\deg(\sigma^*\mathcal M_\sigma),\label{eq:mixedbound}\\
 2\delta_1+2\deg(\sigma^*\mathcal B_\sigma)
     &\geq 2N-2-\epsilon+\deg(\sigma^*\mathcal M_\sigma).
           \label{eq:singbound}
\end{align}
In fact, each right-hand side in
\eqref{eq:jointbound}--\eqref{eq:singbound} can be increased by
\[
 \eta=\sum_{q_W>1}\max\{1,q_W-2\}\ \geq\ (N-a)/3 .
\]
In particular $\eta\geq2N/9$ whenever $V\ne\varnothing$.
\end{corollary}

\begin{proof}
By Corollary~\ref{cor:unitsheets} exactly $a-1$ components
have degree one. Hence
\[
 N-1=\sum_W q_W\geq(a-1)+2(\kappa-a+1).
\]
This and $\deg(\sigma^*\mathcal B_\sigma)\geq N-1-\kappa$ give
\eqref{eq:degreecount}. Adding $a-1\leq\deg(\sigma^*\mathcal U_\sigma)$
gives \eqref{eq:jointbound}. Now add \eqref{eq:globalstrong}
and use $2\delta_1=\mathcal I-1-\epsilon$ for the next two bounds.

For the improvement fix $W$ and write $q=q_W$. We claim that
\[
 B_1+B_2+\tfrac12(U_1+U_2)\ \geq\
 q+\begin{cases}
 0 & q=1,\\
 \max\{1,q-2\} & q>1 .
 \end{cases}
\]
For $q=1$ use $U_i=M_i\geq1$, and for $q\geq3$ use $B_i\geq q-1$.
For $q=2$ only $B_1=B_2=1$ needs proof.

In this case $h_1=h_2=1$ by \eqref{eq:lineB}. Each quadratic
field extension is obtained by adjoining $\sqrt f$ for a
squarefree polynomial $f$ on the corresponding plane. At each
prime factor of $f$ the index is two and the residue degree one,
and elsewhere in the affine plane the extension is unramified.
Hence $\deg f=B_i=1$. Adjoining the square root of a linear
polynomial gives a normal affine plane with one ramified line,
necessarily missing from $W$.

In either plane the rank of $\OO(W)^*/\C^*$ is the number of
missing prime curves. Indeed, by unique factorization their
equations give a free basis modulo constants. If $U_i=0$ for
one projection, this rank is one, so only the ramified line is
missing on each side. Then $M_1=M_2=h_1=h_2=1$, contradicting
Corollary~\ref{cor:minimal} with $m=1$. Thus $U_1,U_2\geq1$,
as claimed. Sum over $W$ and apply Proposition~\ref{prop:aggregate}.
Finally $\max\{1,q-2\}\geq q/3$ for $q\geq2$ and
$\sum_{q_W>1}q_W=N-a$. The last assertion follows from
$3a\leq N$ in Corollary~\ref{cor:unitsheets}.
\end{proof}

\subsection*{Data availability} No datasets were generated or analysed during the current study.

\subsection*{Conflict of interest statement}
The author declares that he has no competing financial
or non-financial interests relevant to this work.
\subsection*{Declaration on the use of generative AI}
The author used OpenAI’s ChatGPT to discuss individual steps in some of the proofs
and to edit the manuscript, including the abstract and introduction. The author checked
the final arguments and takes responsibility for the content of the paper including
the mathematical statements, proofs and references.

\end{document}